\documentclass[pdflatex,sn-mathphys-num]{sn-jnl}
\usepackage[utf8]{inputenc}
\hypersetup{
  pdftitle={Reinforcement Learning for Condition-Based Maintenance of Load-Sharing k-out-of-n Systems with Multi-State Degradation},
  pdfauthor={Maryam Arabzadeh Jamali and Hoang Pham}
}
\usepackage[table]{xcolor}
\usepackage{graphicx}
\usepackage{amsmath,amssymb,amsthm}
\usepackage{lmodern}
\usepackage{array,tabularx,booktabs,makecell,multirow}
\usepackage{float}
\floatstyle{ruled}
\newfloat{algorithm}{htbp}{loa}
\floatname{algorithm}{Algorithm}
\floatstyle{plain}
\newcounter{algline}
\newlength{\algindent}
\newenvironment{algorithmic}{%
  \small\raggedright
  \setlength{\algindent}{0pt}%
  \newcommand{\Require}{\par\noindent\textbf{Require:}\ }%
  \newcommand{\Ensure}{\par\noindent\textbf{Ensure:}\ }%
  \newcommand{\State}{\par\stepcounter{algline}%
    \hangindent=\dimexpr2em+\algindent\relax
    \noindent\makebox[1.55em][r]{\scriptsize\arabic{algline}:}%
    \hspace*{\dimexpr0.45em+\algindent\relax}\ignorespaces}%
  \newcommand{\Comment}[1]{\hfill\(\triangleright\)~##1}%
  \newcommand{\For}[1]{\State\textbf{for} ##1 \textbf{do}\par\addtolength{\algindent}{1.25em}}%
  \newcommand{\EndFor}{\par\addtolength{\algindent}{-1.25em}\State\textbf{end for}}%
  \newcommand{\If}[1]{\State\textbf{if} ##1 \textbf{then}\par\addtolength{\algindent}{1.25em}}%
  \newcommand{\Else}{\par\addtolength{\algindent}{-1.25em}\State\textbf{else}\par\addtolength{\algindent}{1.25em}}%
  \newcommand{\EndIf}{\par\addtolength{\algindent}{-1.25em}\State\textbf{end if}}%
  \newcommand{\Return}{\textbf{return}\nobreakspace}%
  \setcounter{algline}{0}\setlength{\parskip}{1pt}\setlength{\parindent}{0pt}%
}{\par}
\makeatletter
\providecommand{\caption@documentclass}{standard}
\makeatother
\usepackage{subcaption}
\usepackage{microtype}

\definecolor{lightyellow}{RGB}{245,240,200}

\newcolumntype{M}[1]{>{\centering\arraybackslash}m{#1}}
\newcolumntype{L}{>{\raggedright\arraybackslash}X}

\definecolor{headerblue}{RGB}{190,215,235}
\definecolor{presentgreen}{RGB}{226,239,218}
\theoremstyle{thmstyleone}%

\theoremstyle{thmstyletwo}%

\theoremstyle{thmstylethree}%

\begin{document}
\raggedbottom

\title[RL for condition-based maintenance of load-sharing systems]{Reinforcement Learning for Condition-Based Maintenance of Load-Sharing $k$-out-of-$n$ Systems with Multi-State Degradation}

\author[1]{\fnm{Maryam} \sur{Arabzadeh Jamali}}\email{ma1319@scarletmail.rutgers.edu}
\author[1]{\fnm{Hoang} \sur{Pham}}

\affil[1]{\orgdiv{Department of Industrial and Systems Engineering}, \orgname{Rutgers University}, \orgaddress{\city{Piscataway, NJ 08854}, \country{USA}}}

\abstract{This paper proposes a reinforcement learning framework for condition-based maintenance of load-sharing $k$-out-of-$n$ systems subject to multi-state stochastic degradation. Components deteriorate through healthy, degraded, and failed states. Because both failures and degradation reduce the effective capacity of the system, load is redistributed among the remaining components, accelerating their deterioration. This coupling is captured by a bivariate continuous-time Markov chain that tracks the numbers of failed and degraded components, with transition intensities governed by capacity-weighted load-sharing acceleration factors. A production-shortfall penalty links the cost objective to operational performance. The maintenance problem is formulated as a semi-Markov decision process (SMDP) with event-driven decision epochs and holding-time-dependent costs, in which the controller selects among four preventive and corrective actions. A tabular Double Q-learning algorithm with elapsed-time discounting is developed for this SMDP, decoupling action selection from evaluation to reduce overestimation bias near the failure boundary. In a 3-out-of-6 pump-station case study, the learned policy performs within 1\% of a value-iteration benchmark computed on a discretized decision-time approximation, substantially outperforms heuristic policies, and exhibits a state-dependent structure that a single threshold rule cannot represent. A scaling study shows that this accuracy is maintained as the state space grows, while the runtime grows more slowly than that of value iteration. Sensitivity analyses show that the learned policy avoids system failure in every scenario while adapting its structure to the operating and economic conditions.} 

\maketitle
\makeatletter
\def\ps@preprint{\let\@oddhead\@empty\let\@evenhead\@empty
  \def\@oddfoot{\hfill\thepage\hfill}\let\@evenfoot\@oddfoot}
\makeatother
\pagestyle{preprint}\thispagestyle{preprint}
\section{Introduction}\label{sec1}
Reliability, safety, and cost-effectiveness of multi-component systems depend strongly on redundancy structure. Among various configurations, the $k$-out-of-$n$ load-sharing system is widely used in critical infrastructure and industrial applications. Such a system consists of $n$ functionally identical components operating in parallel and remains operational if and only if at least $k$ components are non-failed, so that the remaining $n-k$ components provide redundancy. The defining feature of load-sharing systems is that the total operational load, whether mechanical, hydraulic, electrical, or computational, is distributed among all non-failed components. When a component fails, its share of the load is redistributed among survivors, increasing the stress on each remaining unit and accelerating its degradation and failure rates. This endogenous coupling distinguishes load-sharing systems from classical independent-component redundancy models and makes their maintenance optimization substantially more complex. The configuration arises across many domains: in multi-engine aircraft \cite{WuC2022}, surviving engines must produce additional thrust, increasing fuel consumption and thermal stress; in wind power plants \cite{Eryilmaz2018}, turbine failure raises power demand on survivors, increasing rotor speeds and mechanical loads; in multi-pump hydro-transmission stations \cite{SharifiT2023}, failed pumps elevate flow demand and accelerate seal and impeller wear; and in local area networks \cite{MoXAD2015}, failed nodes redistribute computational load, increasing utilization and thermal output. In each case, failures accelerate subsequent failures, which can trigger cascading failures and severe economic losses \cite{MartinUL2024}.

Condition-based maintenance (CBM) has become the leading paradigm for exploiting real-time condition monitoring data to inform maintenance decisions, enabling timely intervention while avoiding unnecessary downtime. However, designing CBM strategies for load-sharing $k$-out-of-$n$ systems is challenging: stochastic dependency among components is induced by load redistribution, degradation rates evolve as successive failures occur, and operational performance degrades continuously before complete failure. Joint consideration of maintenance scheduling and operational performance under reliability constraints has been identified as a critical research need \cite{ZhouWG2022}. Traditional CBM studies for $k$-out-of-$n$ systems derive maintenance decisions by optimizing inspection intervals and degradation thresholds \cite{BabishinT2016, BjarnasonTB2014}, while a parallel analytical strand applies the first-passage theory of the embedded Markov chain together with the renewal–reward theory to obtain closed-form expressions for the expected cycle length and long-run average cost rate \cite{DeJongeS2020, ZhaoMN2022}. Both approaches are tractable and yield exact optimal thresholds, but are restricted to fixed policy classes in which a single scalar governs maintenance timing and every action is full restoration. Such pre-specified rules may be overly conservative or suboptimal in dynamic operating environments.
Reinforcement learning (RL) offers an alternative: it requires no explicit knowledge of transition probabilities, learns from interaction with the system or a simulator, and adapts to dynamic operating conditions \cite{arabzadeh2023statistical}. Recent studies demonstrate deep RL for preventive maintenance in flow line systems \cite{HungSL2024} and RL-assisted meta-heuristics for multi-component maintenance planning \cite{KosanogluAT2023}, while Ortner \cite{Ortner2013} establishes convergence guarantees for RL under the average-reward criterion. However, existing RL-based maintenance studies predominantly adopt discrete-time MDP or deep Q-network formulations that implicitly assume fixed decision steps. This is inadequate for load-sharing systems, where the sojourn time in each state varies with the state-dependent exit rate and directly determines the operating and shortfall costs accumulated: collapsing variable holding times to a per-step expectation discards economically relevant information and distorts the relative weighting of costs across states. A standard remedy, uniformization, introduces a uniform transition rate with compensating self-loops; while value-preserving under certain conditions, it weakens the physical interpretation of sojourn times, approximates holding-time-dependent operating costs by expected per-step costs, and distorts relative time scales across states, all of which are particularly harmful where failure intensity varies strongly with system condition. These limitations motivate formulating the problem as a semi-Markov decision process (SMDP) with an RL solution framework tailored to continuous-time load-sharing systems with three-state components. The proposed approach makes decisions at CTMC jump epochs, accumulates costs over exponential holding times, and applies discounting over real elapsed time, thereby preserving the continuous-time dynamics and cost structure.

The main contributions are fourfold. First, a bivariate CTMC is developed that tracks the joint numbers of failed and degraded components, with state-dependent transition intensities governed by capacity-weighted acceleration factors; all three transition types (healthy $\rightarrow$ degraded, degraded $\rightarrow$ failed, healthy $\rightarrow$ failed) are subject to load-dependent acceleration, and a production shortfall penalty captures the economic cost of operating below demand. Second, the CBM problem is formulated as a continuous-time SMDP with event-driven decision epochs, preserving the physical time structure of the degradation process. Third, a tabular Double Q-learning algorithm is developed for the embedded SMDP, decoupling action selection from value evaluation to reduce overestimation bias near failure boundaries, with the discount applied over real elapsed time rather than per event step. Fourth, numerical experiments of a 3-out-of-6 parallel pump system show that the learned policy performs within 1\% of the value-iteration benchmark, and sensitivity analysis with respect to transition rates, load-sharing intensity, and cost parameters reveal policy phase transitions.

The remainder of this paper is organized as follows. Section~\ref{sec2} reviews the literature on $k$-out-of-$n$ and load-sharing maintenance, SMDP-based maintenance optimization, and reinforcement learning for maintenance, and identifies the research gap. Section~\ref{sec3} presents the system model, state space, and state-dependent transition intensities. Section~\ref{sec4} derives the embedded jump chain and formulates the SMDP. Section~\ref{sec5} defines the admissible actions, post-decision state mapping, and cost structure. Section~\ref{sec6} presents the Double SMDP Q-learning algorithm. Section~\ref{sec7} reports the numerical case study, including policy analysis, benchmarking against value iteration, scalability, and sensitivity analysis. Section~\ref{sec8} concludes the paper and identifies directions for future research.

\section{Literature Review}\label{sec2}
\subsection{Maintenance of load-sharing \texorpdfstring{$k$-out-of-$n$}{k-out-of-n} Systems}\label{Maintenance}
Maintenance optimization of $k$-out-of-$n$ systems has been extensively studied, mainly under the assumption of two-state (operating and failed) components with hidden or observable failures and optimizing inspection and replacement decisions within a predefined policy class \cite{DeJongeS2020}. The first group of studies addresses inspection planning of $k$-out-of-$n$ systems. Babishin \& Taghipour \cite{BabishinT2016} jointly optimized the inspection interval and repair strategy for $k$-out-of-$n$ systems with hidden failures over a finite life cycle, Bjarnason et al. \cite{BjarnasonTB2014} integrated inspection timing with spare-parts inventory under a non-homogeneous Poisson failure process, and Sharifi \& Taghipour \cite{SharifiT2020} extended inspection optimization to systems with non-identical components through an analytical expected-cost model. Wang et al. \cite{WangYW2022} developed extended age-based maintenance models for series and parallel systems, Zhao et al. \cite{ZhaoMN2022} incorporated deviation costs between planned and failure-induced replacement into preventive replacement policies for parallel systems, and Zhu \cite{Zhu2022} proposed a reliability framework for complex systems under imperfect maintenance. In these studies, maintenance decisions are obtained by optimizing the parameters of a predefined policy, such as an inspection interval, a replacement age, or a replacement threshold, rather than by selecting among alternative maintenance actions according to the observed system state.

Empirical evidence indicates that many engineering components follow a three-state degradation process including a healthy, a degraded but operational, and a failed state. This three-state characterization has been documented for mechanical components subject to fatigue crack propagation \cite{ZhangHF2016}, multi-state systems in wind energy applications \cite{Eryilmaz2018}, and components whose insulation or protective layers degrade progressively before catastrophic failure. Degraded components incur higher operating costs and failure risk, so representing the intermediate state explicitly is important for maintenance decisions. Most CBM studies with three-state components consider single-unit systems, and extending these frameworks to multi-component load-sharing systems introduces additional complexity due to coupled state transitions and system-level performance constraints.

In load-sharing systems, the failure of a component increases the workload of the survivors, accelerating their degradation and failure and violating the commonly adopted independence assumption \cite{AmariB2008, ChenYL2019, TaghipourK2015}. Reliability models for such systems include foundational results for systems in which failures induce higher hazard rates in survivors \cite{Scheuer1988}, closed-form reliability under equal load sharing with non-identical components or arbitrary failure distributions \cite{Liu1998, HuangX2010}, interacting Markov subsystems with a multi-engine aircraft application \cite{WuC2022}, and competing soft and hard failures under load redistribution \cite{NezakatiR2020}.

Maintenance optimization for load-sharing $k$-out-of-$n$ systems is comparatively less explored. Taghipour \& Kassaei \cite{TaghipourK2015} optimized periodic inspection with minimal repair, Ahmadi \cite{ahmadi2020reliability} jointly optimized the inspection interval and a threshold-based replacement policy under hidden failures and copula-based lifetime dependence, and Sharifi et al. \cite{SharifiTA2021, SharifiTA2022} extended inspection optimization to hybrid mixed redundancy with imperfect switches and to state-dependent non-periodic inspection intervals. Arabzadeh Jamali \& Pham \cite{arabzadeh2022opportunistic} proposed an opportunistic maintenance policy combining minimal repair and corrective maintenance, based on failure-count threshold; Zhao et al. \cite{ZhaoPZ2023} derived inspection policies under failure dependence using a tempered failure rate model; and Sharifi \& Taghipour \cite{SharifiT2023} optimized inspection intervals for weighted $k$-out-of-$n$ systems with multi-state load-sharing components. These studies yield tractable and often exact solutions, but they optimize predefined inspection intervals or threshold-type rules, mostly for binary components. Such policy classes cannot represent state-dependent selection among multiple maintenance actions when three-state components are coupled through load sharing across all transition types. The present work retains the continuous-time Markov structure of these models while learning a state-dependent policy that is not restricted to a threshold class.

\subsection{SMDP-based maintenance optimization}\label{SMDP_Maintenance_lit}
Semi-Markov decision processes are used in maintenance optimization when decision epochs or state-holding times are random. Chen \&  Trivedi \cite{chen2005optimization} formulated CBM of a single deteriorating device as an SMDP and jointly optimized the inspection rate and maintenance policy. They showed that when deterioration rates are equal across stages, the optimal policy is a dynamic threshold whose value depends on the inspection rate. Wang et al. \cite{wang2021optimal} developed an SMDP-based CBM framework for a balanced multi-component system whose condition depends on component degradation levels and on differences between symmetric positions, optimizing preventive thresholds under independent degradation processes. Salari and Makis \cite{salari2020application} studied a multi-unit production system in which each unit follows a three-state continuous-time Markov chain, the production rate depends on unit conditions, and decisions depend on the number of units in each state; the optimal policy is obtained by dynamic programming and validated through an SMDP policy-iteration formulation. This study is closest to the present work in its multi-unit three-state representation and production-dependent costs, but it does not consider load-sharing and relies on model-based optimization.
Reinforcement learning has also been applied to SMDPs. Das et al. \cite{das1999solving} introduced the average-reward SMART algorithm and applied it to preventive maintenance of a production-inventory system, and Adsule et al. \cite{adsule2020reinforcement} used SMART to learn both maintenance actions and inspection schedules for a single deteriorating component. Collectively, these studies establish the use of random holding times, irregular decision epochs, and state-dependent maintenance decisions, but they concern single units, independent units, or model-based solutions, and none incorporates degradation dependence induced by load redistribution.

\subsection{Reinforcement learning for maintenance optimization}\label{Reinforcement}
Reinforcement learning has attracted growing interest in maintenance optimization because it learns decision policies from interaction with a system or simulator without requiring an explicit transition model \cite{arabzadeh2023statistical}. Applications include deep RL for preventive maintenance of deteriorating machines in flow lines \cite{HungSL2024}, deep-RL-assisted simulated annealing for maintenance planning \cite{KosanogluAT2023}, double deep Q-networks for serial production lines with intermediate buffers \cite{HuangCA2020}, joint production, maintenance, and quality control of a deteriorating manufacturing system \cite{ParaschoKK2020}, RL based on stochastic dynamic programming for deteriorating production processes monitored through product quality \cite{RasayNG2022}, linear-programming-enhanced RL for maintenance scheduling under uncertainty \cite{HuWPL2022}, Bayesian-network-based deep RL for gas-supply reliability in pipeline networks \cite{FanSZ2022}, and Q-learning with a two-dimensional Markov deterioration model for bridge maintenance \cite{XuA2022}. Among these, Paraschos et al. \cite{ParaschoKK2020} are closest to the present work in including operational performance in the objective, and Xu \& Azhari \cite{XuA2022} in using a bi-variate state space but considering binary component states; neither considers multi-component load sharing.

Another group of studies addresses component interactions in multi-component systems. Zhang \& Si \cite{ZhangS2020} developed a deep RL framework for CBM of multi-component systems under dependent competing risks with stochastic and economic dependence. Yang et al. \cite{yang2022condition} proposed improved Q-learning and deep Q-learning methods with pre-learning and re-learning for imperfect repair and replacement in systems of different configurations. Nguyen et al. \cite{nguyen2022artificial} combined an artificial-neural-network cost predictor with a customized value-decomposition network for large multi-state systems with independent component degradation, and Do et al. \cite{do2024multi} modeled degradation interaction among components and applied Weighted QMIX under stochastic and economic dependence. These studies extend RL to large decision spaces and dependent components, but they are formulated as discrete-time or periodically inspected MDPs with fixed decision steps. None represents failure-induced load redistribution through continuous-time, state-dependent transition intensities, or accumulates operating costs over stochastic sojourn times.

\subsection{Research gap}\label{Gap}
The reviewed literature addresses the main elements of the present problem through largely separate research streams. Load-sharing maintenance studies model failure-induced dependence but optimize inspection intervals or threshold-type policies; SMDP-based studies represent random holding times and, in some cases, production-dependent costs, but for single or independent units and mostly through model-based optimization; and RL-based studies learn state-dependent policies for multi-component systems, but in fixed-step formulations without load-sharing. However, these features have not been jointly integrated within a unified maintenance framework. Table~\ref{tab:literature_comparison} summarizes these differences.

\begin{table}[!htbp]
\centering
\caption{Comparison of closely related RL-based, SMDP-based, and
load-sharing maintenance studies.}
\label{tab:literature_comparison}

\fontsize{5.8}{6.6}\selectfont
\setlength{\tabcolsep}{1.2pt}
\renewcommand{\arraystretch}{1.08}
\setlength{\arrayrulewidth}{0.35pt}
\arrayrulecolor{gray!70}

\begin{tabular}{|M{2.07cm}|M{2.32cm}|M{1.25cm}|M{2.30cm}|M{0.98cm}|M{1.48cm}|M{0.95cm}|M{0.85cm}|}
\hline

\rowcolor{gray!25}
\textbf{Study}
&
\textbf{\makecell{System\\config.}}
&
\textbf{\makecell{Comp.\\states}}
&
\textbf{\makecell{Solution\\algorithm}}
&
\textbf{\makecell{Load-\\sharing}}
&
\textbf{\makecell{Inter-\\dependency}}
&
\textbf{SMDP}
&
\textbf{\makecell{Perf.\\cost}}
\\
\hline

\textbf{\makecell{Yang et al.\\(2022)}}
&
Multi-comp., arbitrary structure
&
Multi-state
&
Improved Q-learning / deep Q-learning
&
$\times$
&
$\times$
&
$\times$
&
$\times$
\\
\hline

\textbf{\makecell{Adsule et al.\\(2020)}}
&
Single comp.
&
Multi-state
&
SMART
&
$\times$
&
\textemdash
&
$\checkmark$
&
$\times$
\\
\hline

\textbf{\makecell{Do et al.\\(2024)}}
&
Multi-comp., series--parallel
&
Multi-state
&
Weighted QMIX
&
$\times$
&
$\checkmark$
&
$\times$
&
$\times$
\\
\hline

\textbf{\makecell{Nguyen et al.\\(2022)}}
&
Multi-comp., series/\allowbreak parallel/\allowbreak mixed
&
Multi-state
&
Customized VDN
&
$\times$
&
$\times$
&
$\times$
&
$\times$
\\
\hline

\textbf{\makecell{Zhang \& Si\\(2020)}}
&
Multi-comp., series-type
&
Multi-state
&
DDQN
&
$\times$
&
$\checkmark$
&
$\times$
&
$\times$
\\
\hline

\textbf{\makecell{Salari \& Makis\\(2020)}}
&
Multi-unit production system
&
Three-state
&
Policy-iteration validation
&
$\times$
&
$\times$
&
$\checkmark$
&
$\checkmark$
\\
\hline

\textbf{\makecell{Wang et al.\\(2021)}}
&
Multi-comp., balanced system
&
Multi-state
&
Simulation-based threshold search
&
$\times$
&
$\times$
&
$\checkmark$
&
$\times$
\\
\hline

\textbf{\makecell{Chen \& Trivedi\\(2005)}}
&
Single comp.
&
Multi-state
&
Value iteration; inspection-rate search
&
$\times$
&
\textemdash
&
$\checkmark$
&
$\times$
\\
\hline

\textbf{\makecell{Sharifi \&\\Taghipour(2023)}}
&
Weighted $k$-out-of-$n$
&
Multi-state
&
K-BME
&
$\checkmark$
&
$\checkmark$
&
$\times$
&
\textbf{P}
\\
\hline

\textbf{\makecell{Ahmadi\\(2020)}}
&
Load-sharing $k$-out-of-$n$
&
Binary
&
Numerical joint search
&
$\checkmark$
&
$\checkmark$
&
$\times$
&
$\times$
\\
\hline

\textbf{\makecell{Zhao et al.\\(2023b)}}
&
Hierarchical $k$-out-of-$n$
&
Binary
&
Coupling-search FSD; sampling
&
$\checkmark$
&
$\checkmark$
&
$\times$
&
$\times$
\\
\hline

\textbf{\makecell{Sharifi et al.\\(2022)}}
&
$k$-out-of-$n$ with mixed redundancy
&
Binary
&
Heuristic search; genetic algorithm
&
$\checkmark$
&
$\checkmark$
&
$\times$
&
\textbf{P}
\\
\hline

\rowcolor{presentgreen}
\textbf{\makecell{Present\\study}}
&
Load-sharing $k$-out-of-$n$
&
Three-state
&
Double Q-learning
&
$\checkmark$
&
$\checkmark$
&
$\checkmark$
&
$\checkmark$
\\
\hline

\end{tabular}

\vspace{1mm}

\begin{minipage}{0.985\linewidth}
\fontsize{6.3}{7.3}\selectfont
\textit{Notes:}
$\checkmark$ = included;
$\times$ = not included;
\textbf{P} = partial inclusion; and
\textemdash{} = not applicable.
\end{minipage}

\end{table}
Consequently, the contribution of the present study lies in the joint integration of a load-sharing $k$-out-of-$n$ system with three-state components; load-dependent acceleration of the healthy-to-degraded, healthy-to-failed, and degraded-to-failed transitions; event-driven SMDP decision epochs with elapsed-time discounting; Double Q-learning over multiple maintenance actions; and performance-loss and unmet-demand costs accumulated over stochastic sojourn times. Three aspects remain unresolved in the reviewed literature. First, none of the reviewed RL-based maintenance studies considers a multi-state $k$-out-of-$n$ load-sharing system in which redistributed load modifies both degradation and failure intensities. Second, reviewed load-sharing maintenance studies optimize predefined inspection intervals or threshold-type policies rather than learning state-dependent actions at event-driven decision epochs. Third, the reviewed SMDP and RL-SMDP studies do not jointly couple stochastic holding times, system capacity, and unmet-demand costs in a multi-component load-sharing environment. This integration is required rather than optional: under load sharing, the state-dependent exit rate determines both the sojourn time and the operating and shortfall costs accumulated before the next decision, so a fixed-step formulation distorts both.
\section{System description and modeling assumptions}\label{sec3}
\subsection{Problem Description}\label{Description}
We consider a $k$-out-of-$n$ load-sharing system of $n$ identical components operating in parallel to meet a constant demand rate $D$. The system is functional if and only if at least $k$ components are non-failed. Each component evolves through three condition states, healthy (0), degraded (1), or failed (2), and the system is continuously monitored so that all component states are fully observable. Because the load is redistributed among the operating components as components degrade or fail, the components are stochastically dependent: as the effective capacity of the system decreases, each operating component carries a larger share of the load and deteriorates faster. The system output is the aggregate production of the operating components, and any shortfall relative to $D$ incurs a lost-demand penalty. A healthy unit contributes at rate $P_0$ and a degraded unit at the reduced rate $P_1 < P_0$. The objective is to determine a state-dependent maintenance policy that minimizes the expected long-run average cost rate, comprising operating-inefficiency, demand-shortfall, maintenance, and system-failure costs. The Q-learning algorithm operates under a discounted SMDP criterion with continuous-time discount rate $\beta>0$; the connection between the two criteria is established in Section~\ref{sec6}.

\subsection{Component deterioration model}\label{Component}
Each component follows a three-state deterioration process modeled by a homogeneous continuous-time Markov chain. The transition from healthy to degraded ($0\rightarrow1$) represents gradual wear accumulation, and the transition from degraded to failed ($1\rightarrow2$) represents functional failure. Although physical degradation is continuous, a component is assumed to enter the degraded state once its condition crosses a critical threshold beyond which the failure rate becomes non-negligible. This is consistent with the delay-time concept \cite{Christer1999}, which characterizes failure as a two-phase process consisting of a latent deterioration period followed by a terminal failure stage. A direct healthy-to-failed transition ($0\rightarrow2$) models abrupt failure due to overload or external shock. Conditional on the system state, each component evolves as a three-state continuous-time Markov chain whose intensities depend on the load-sharing condition (Section~\ref{sec:transition-intensities}), so that the joint system process is a time-homogeneous CTMC.

The three-state representation can be viewed as an aggregation of a finer degradation scale with $L$ condition levels, in which levels $1,\dots,M$ form the healthy regime, levels $M+1,\dots,L-1$ the degraded regime, and level $L$ the failed state; the regime boundaries correspond to the onset of measurable performance loss and to functional failure. The framework extends to more condition states, but the population-count state then requires $L-1$ coordinates and the state space grows as $O(n^{L-1})$. Three states capture the essential distinction between healthy, degraded, and failed operation while keeping the state space quadratic in $n$.

\subsection{Model assumptions}\label{Model-assum}
\textbf{(A1) Load-sharing and stochastic dependency.} The system load is shared among operating components in proportion to their capacities, so that each operating component carries the same load per unit of capacity. As components degrade or fail, the effective capacity decreases and the load on each operating component increases, accelerating its deterioration and failure through state-dependent intensities. This induces stochastic dependency among components while preserving the Markov property of the joint process. Because component sojourn times are exponential and conditionally independent given the system state, simultaneous transitions of two or more components occur with probability zero, and each system-level transition is triggered by a single component event.\newline
\textbf{(A2) System operation and failure criterion.} The system is operational while the number of failed components satisfies $i\le n-k$. When $i=n-k+1$, fewer than $k$ components remain operational and the system fails. System failure is self-announcing and incurs a one-time penalty cost $C_{\mathrm{fail}}$.\newline
\textbf{(A3) Production and demand shortfall.} A healthy component produces at rate $P_0$ and a degraded component at the reduced rate $P_1=\rho P_0$, where $\rho\in(0,1)$ is the degraded capacity ratio; failed components produce nothing. Whenever total production falls below the demand rate $D$, a penalty proportional to the unmet demand is incurred.\newline
\textbf{(A4) Maintenance actions.} Two types of maintenance are considered. Preventive maintenance (PM) restores a degraded component to the healthy state at cost $c_{\mathrm{PM}}$ per unit, and corrective maintenance (CM) replaces a failed component with an as-good-as-new unit at cost $c_{\mathrm{CM}}>c_{\mathrm{PM}}$ per unit. A fixed setup cost $C_0$ is incurred whenever any maintenance is performed, regardless of the number of components serviced. Both actions are perfect. Maintenance is also treated as instantaneous, since maintenance durations are negligible relative to component sojourn times and renewal-cycle lengths. At each decision epoch the controller selects one of four actions:
\begin{itemize}
\item $a=0$: do nothing;
\item $a=1$: PM on all degraded components;
\item $a=2$: CM on all failed components;
\item $a=3$: PM and CM simultaneously, restoring the system to the all-healthy state.
\end{itemize}
The model therefore captures three types of dependency: stochastic (load sharing), structural (the $k$-out-of-$n$ configuration), and economic (the fixed setup cost, which makes joint maintenance cost-effective).
\subsection{State space}\label{subsec:statespace}
Let $N_2(t)$ and $N_1(t)$ denote the numbers of failed and degraded components at time $t$. The system state is
\[
s(t)=(i,j)=\big(N_2(t),\,N_1(t)\big),
\]
and the number of healthy components is $h(i,j)=n-i-j$. The initial state is $s(0)=(0,0)$, with all components healthy. The state space $\mathcal{S}=\{(i,j):i\ge0,\ j\ge0,\ i+j\le n\}$ is partitioned into operational and failure sets
\[
\mathcal{S}_{\mathrm{up}}=\{(i,j)\in\mathcal{S}: i\le n-k\},\qquad
\mathcal{S}_{\mathrm{down}}=\{(i,j)\in\mathcal{S}: i> n-k\}.
\]
The process $\{s(t),\,t\ge0\}$ is a two-dimensional continuous-time Markov population process on $\mathcal{S}$, with transition rates that depend on the state through load sharing. The number of operational states is
\[
|\mathcal{S}_{\mathrm{up}}|=\sum_{i=0}^{n-k}(n-i+1)=\frac{(n-k+1)(n+k+2)}{2}.
\]
The joint evolution of $\left(N_2\left(t\right),N_1\left(t\right)\right)$ is a two-dimensional continuous-time Markov population process; transition rates are state-dependent through load sharing, but the Markov property is preserved. The process $X\left(t\right)=\left(N_2\left(t\right),N_1\left(t\right)\right),t\geq0$ is a CTMC on $\mathcal{S}$ with the initial condition $X\left(0\right)=\left(0,0\right)$.
\subsection{State-dependent transition intensities}\label{sec:transition-intensities}
\subsubsection{Load-sharing acceleration factors}\label{sec:acceleration-factors}
Under the capacity-weighted load-sharing rule, the total system load is distributed among operating components in proportion to their capacities. A healthy component contributes one unit of effective capacity, a degraded component contributes the fraction $\rho$, and a failed component contributes none. The effective load-carrying capacity in state $(i,j)$ is therefore
\begin{equation}
n_{\mathrm{eff}}(i,j) = (n - i - j) + \rho j .
\label{eq:neff}
\end{equation}
Since the system is designed to carry the nominal load with all $n$ components healthy, a reduction in effective capacity increases the load carried by each unit of remaining capacity. This increase in relative to the all-healthy state is measured by the load amplification factor
\begin{equation}
\Lambda(i,j) = \frac{n}{n_{\mathrm{eff}}(i,j)} \geq 1 .
\label{eq:lambda-amp}
\end{equation}
Higher load accelerates deterioration. Following the inverse power stress-life relation widely used in accelerated life modeling \cite{nelson2009accelerated}, in which the hazard rate scales as a power of the applied stress, each transition intensity is scaled by a power of the amplification factor:
\begin{equation}
\varphi_{01}(i,j) = \Lambda(i,j)^{\eta_{01}}, \qquad
\varphi_{12}(i,j) = \Lambda(i,j)^{\eta_{12}}, \qquad
\varphi_{02}(i,j) = \Lambda(i,j)^{\eta_{02}},
\label{eq:phi}
\end{equation}
where $\eta_{01}, \eta_{12}, \eta_{02} \geq 0$ are load-sensitivity exponents for the healthy-to-degraded, degraded-to-failed, and healthy-to-failed transitions, respectively. Distinct exponents allow gradual wear and abrupt overload failure to respond differently to elevated stress. The acceleration factors have the following properties:
\begin{itemize}
\item $\varphi_{\cdot}(i,j) \geq 1$ for all states; when the corresponding exponent is positive, equality holds only in the all-healthy state $(0,0)$..
\item When the corresponding exponent is positive, each factor is strictly increasing in $i$, and also in $j$ when $\rho<1$, since both failures and degradation reduce $n_{\mathrm{eff}}$.
\item Setting $\eta_{01} = \eta_{12} = \eta_{02} = 0$ gives $\varphi_{\cdot} \equiv 1$, recovering the independent-component model with nominal rates.
\item Setting $\rho = 1$ gives $n_{\mathrm{eff}} = n - i$, so that only failures affect the load pool. The capacity-weighted formulation ($\rho < 1$) instead allows degraded components to relieve the load on healthy units partially, but not fully.
\end{itemize}
The dependence of $\varphi_{\cdot}(i,j)$ on both $i$ and $j$ through $n_{\mathrm{eff}}(i,j)$ is the mechanism by which stochastic dependency arises: the condition of every component influences the transition intensities of every other component.
\subsubsection{Transition intensities}\label{sec:intensities}
\begin{figure}
    \centering
    \includegraphics[width=0.5\linewidth]{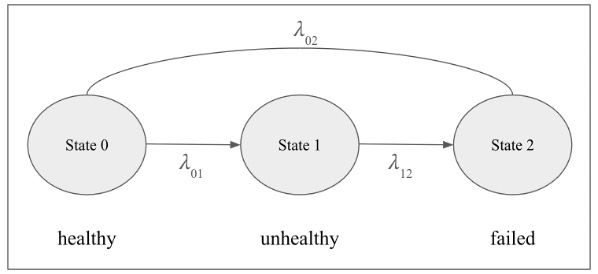}
    \caption{Component-level state-transition diagram. Circles represent component health states (healthy, degraded, failed); arrows indicate transitions due to gradual degradation or abrupt failure.}
    \label{fig:comp_trans}
\end{figure}

For any operational state $(i,j) \in \mathcal{S}_{\mathrm{up}}$, three transitions are admissible. Each intensity is the number of components eligible for the transition multiplied by the load-adjusted per-component rate; an intensity is zero when the corresponding count is zero.
\textbf{Healthy $\rightarrow$ degraded.} Each of the $h(i,j)=n-i-j$ healthy components degrades at the load-adjusted rate $\lambda_{01}\varphi_{01}(i,j)$, where $\lambda_{01}$ is the nominal per-component rate and $\varphi_{01}(i,j)$ is the acceleration due to the current load. The aggregate intensity is
\begin{equation}
q_{(i,j),(i,j+1)} = (n-i-j)\,\lambda_{01}\,\varphi_{01}(i,j).
\label{eq:q01}
\end{equation}
\textbf{Degraded $\rightarrow$ failed.} Each of the $j$ degraded components fails at the load-adjusted rate $\lambda_{12}\varphi_{12}(i,j)$. A failure increases the failed count by one and decreases the degraded count by one, therefore
\begin{equation}
q_{(i,j),(i+1,j-1)} = j\,\lambda_{12}\,\varphi_{12}(i,j).
\label{eq:q12}
\end{equation}
\textbf{Healthy $\rightarrow$ failed.} Each healthy component may also fail abruptly due to shock, overload, or a latent defect, at the load-adjusted rate $\lambda_{02}\varphi_{02}(i,j)$, therefore
\begin{equation}
q_{(i,j),(i+1,j)} = (n-i-j)\,\lambda_{02}\,\varphi_{02}(i,j).
\label{eq:q02}
\end{equation}
The baseline intensities are assumed to satisfy $\lambda_{02} < \lambda_{01} < \lambda_{12}$. The first inequality reflects that abrupt healthy-to-failed transitions are less frequent than gradual healthy-to-degraded deterioration. The second reflects the empirically common observation that a degraded component fails more rapidly than a healthy component deteriorates. The admissible component-level transitions are illustrated in Fig.~\ref{fig:comp_trans}.  
\section{Semi-Markov decision process formulation}\label{sec4}
Building on the uncontrolled CTMC of Section~\ref{sec3}, this section formulates the controlled maintenance problem as a semi-Markov decision process (SMDP) with event-driven decision epochs.

\subsection{Embedded jump chain}\label{Embedded}
The state process $\{X(t),\,t\ge0\}$ is a time-homogeneous CTMC on the finite state space $\mathcal{S}$. Its infinitesimal generator $Q=(q_{s\to s'})$ has off-diagonal entries given by the intensities \eqref{eq:q01}--\eqref{eq:q02} and diagonal entries $-\nu(s)$, where the total exit rate from an operational state $s=(i,j)$ is
\begin{equation}
\nu(s)=q_{(i,j),(i,j+1)}+q_{(i,j),(i+1,j-1)}+q_{(i,j),(i+1,j)} .
\label{eq:nu}
\end{equation}
Since the system stops operating upon failure, the states in $\mathcal{S}_{\mathrm{down}}$ are absorbing in the uncontrolled chain; under control they are left immediately through mandatory restoration (Section~\ref{timehomog}). Because $\mathcal{S}$ is finite and all intensities are finite, the CTMC is non-explosive. Moreover, every operational state has $n-i\ge k\ge1$ non-failed components and all baseline rates are positive, so $\nu(s)>0$ for all $s\in\mathcal{S}_{\mathrm{up}}$, and no operational state is absorbing.

Let $T_0=0$ and $T_{m+1}=\inf\{t>T_m: X(t)\neq X(T_m)\}$ denote successive jump epochs. Define the embedded jump chain $Y_m=X(T_m)=\big(N_2(T_m),N_1(T_m)\big)$, the state after the $m$-th event, and the holding times $\tau_m=T_{m+1}-T_m$. By the standard jump-chain and holding-time decomposition of a CTMC:
\begin{enumerate}
\item $\{Y_m\}_{m\ge0}$ is a time-homogeneous discrete-time Markov chain on $\mathcal{S}$ with transition probabilities
\begin{equation}
\Pr\{Y_{m+1}=s'\mid Y_m=s\}=\frac{q_{s\to s'}}{\nu(s)},\qquad s'\neq s;
\label{eq:jump}
\end{equation}
\item Conditional on $Y_m=s$, the holding time satisfies $\tau_m\sim\mathrm{Exp}(\nu(s))$, with $\mathbb{E}[\tau_m\mid Y_m=s]=1/\nu(s)$, and is independent of the next state $Y_{m+1}$ and of the past;
\item The process $X(t)$ can be reconstructed from the jump chain $\{Y_m\}$ and the holding times $\{\tau_m\}$.
\end{enumerate}
For $s=(i,j)$, \eqref{eq:jump} gives the three jump probabilities
\begin{align}
\Pr\{(i,j)\to(i,j+1)\}&=\frac{q_{(i,j),(i,j+1)}}{\nu(s)}, \label{eq:p01}\\
\Pr\{(i,j)\to(i+1,j-1)\}&=\frac{q_{(i,j),(i+1,j-1)}}{\nu(s)}, \label{eq:p12}\\
\Pr\{(i,j)\to(i+1,j)\}&=\frac{q_{(i,j),(i+1,j)}}{\nu(s)}, \label{eq:p02}
\end{align}
which sum to one by \eqref{eq:nu}. Because the load-adjusted intensities $\lambda_{01}\varphi_{01}(i,j)$, $\lambda_{12}\varphi_{12}(i,j)$, and $\lambda_{02}\varphi_{02}(i,j)$ depend on both $i$ and $j$ through $n_{\mathrm{eff}}(i,j)$, both the exit rate $\nu(s)$ and the jump probabilities vary across the state space.

\subsection{Controlled SMDP}\label{timehomog}
Maintenance decisions are made at the jump epochs $T_m$, $m\ge0$, and we retain the notation $Y_m$ and $\tau_m$ for the controlled process. At epoch $T_m$ the controller observes $Y_m=s$ and selects an action $a_m=a\in\mathcal{A}(s)$. The action takes effect instantaneously and moves the system to the post-decision state $\tilde{s}=g(s,a)$ defined in Section~\ref{sec5}. The next sojourn therefore starts from $\tilde{s}$ rather than from $s$, and properties (1) and (2) apply with $s$ replaced by $\tilde{s}$:
\begin{equation}
\tau_m\mid(Y_m=s,a_m=a)\sim\mathrm{Exp}\big(\nu(\tilde{s})\big),\qquad
\Pr\{Y_{m+1}=s'\mid Y_m=s,a_m=a\}=\frac{q_{\tilde{s}\to s'}}{\nu(\tilde{s})},
\label{eq:controlled}
\end{equation}
with $\tau_m$ and $Y_{m+1}$ conditionally independent given $(Y_m,a_m)$. The uncontrolled chain is the special case $a=0$, for which $\tilde{s}=s$. Every admissible action maps an operational state to an operational state, and the only admissible action in $\mathcal{S}_{\mathrm{down}}$ restores the system to $(0,0)$. Hence $\tilde{s}\in\mathcal{S}_{\mathrm{up}}$ and $\nu(\tilde{s})>0$ at every decision epoch. Because \eqref{eq:controlled} depends only on $(s,a)$ and not on absolute time, the process under any stationary policy is time-homogeneous, while the time between consecutive decisions is random, with a state- and action-dependent distribution. The maintenance problem is therefore an SMDP with exponential sojourn times, equivalently a continuous-time MDP with decisions at jump epochs.
\section{Maintenance policy optimization}\label{sec5}
\subsection{Admissible action sets}\label{Admissible}
At each decision epoch the controller selects an action from the state-dependent admissible set $\mathcal{A}(s)$. The candidate actions are:
\begin{itemize}
\item $a=0$: do nothing;
\item $a=1$: PM on all degraded components;
\item $a=2$: CM on all failed components;
\item $a=3$: PM on all degraded components and CM on all failed components.
\end{itemize}
For an operational state $s=(i,j)\in\mathcal{S}_{\mathrm{up}}$, an action is admissible only if it services at least one component: action 0 is always admissible, action 1 requires $j\ge1$, action 2 requires $i\ge1$, and action 3 requires $i+j\ge1$. Upon system failure, operation cannot continue and full restoration is mandatory, so $\mathcal{A}(s)=\{3\}$ for $s\in\mathcal{S}_{\mathrm{down}}$.

\subsection{Post-decision state mapping}\label{Mapping}
Since maintenance is instantaneous, each action moves the system from $s=(i,j)$ to the post-decision state
\begin{equation}
g\big((i,j),0\big)=(i,j),\quad
g\big((i,j),1\big)=(i,0),\quad
g\big((i,j),2\big)=(0,j),\quad
g\big((i,j),3\big)=(0,0).
\label{eq:g}
\end{equation}
Action 1 restores all $j$ degraded components and leaves the $i$ failed components unchanged, action 2 replaces all $i$ failed components and leaves the $j$ degraded components unchanged, and action 3 restores the entire system. The transition intensities, holding time, and operating cost of the next sojourn are evaluated at $\tilde{s}=g(s,a)=(\tilde{\imath},\tilde{\jmath})$ (Section~\ref{timehomog}). Every visit to $(0,0)$, whether through mandatory restoration after a system failure or through a voluntary full restoration, is a regeneration epoch of the controlled process, since under a stationary policy the future evolution from $(0,0)$ is independent of the past.

\subsection{Cost structure}\label{Cost}
All costs are non-negative and are to be minimized. They comprise a operating cost accumulated over each sojourn, maintenance costs incurred at decision epochs, and a penalty incurred upon system failure.

\subsubsection{Operating cost rate}\label{Running}
The production capacity of the system in post-decision state $\tilde{s}=(\tilde{\imath},\tilde{\jmath})$, measured in units of the healthy-component production rate $P_0$ (Assumption A3), is
\begin{equation}
\mathrm{Cap}(\tilde{s})=(n-\tilde{\imath}-\tilde{\jmath})+\rho\,\tilde{\jmath},
\label{eq:Cap}
\end{equation}
which coincides with the effective load-carrying capacity $n_{\mathrm{eff}}(\tilde{s})$ in \eqref{eq:neff}. The same quantity therefore governs both the load-sharing acceleration of the transition intensities and the production available to meet demand. The unmet demand is defined as
\begin{equation}
D_{\mathrm{unmet}}(\tilde{s})=\max\{0,\; D-\mathrm{Cap}(\tilde{s})\}.
\label{eq:D-unmet}
\end{equation}
The operating cost rate in post-decision state $\tilde{s}$ is
\begin{equation}
c(\tilde{s}) = C_{\mathrm{perf}}\,\tilde{\jmath} + C_{\mathrm{unmet}}\,D_{\mathrm{unmet}}(\tilde{s}),
\label{eq:running}
\end{equation}
where $C_{\mathrm{perf}}\ge0$ is the performance-loss cost per degraded component per unit time and $C_{\mathrm{unmet}}\ge0$ is the penalty per unit of unmet demand per unit time. Since the state remains $\tilde{s}$ throughout the sojourn, the operating cost accumulated over a holding time $\tau$ is $\int_0^\tau c(\tilde{s})\,dt=c(\tilde{s})\,\tau$.

\subsubsection{Maintenance cost and one-step reward}\label{One-StepCost}
For the pre-decision state $s=(i,j)$, the variable maintenance cost is
\begin{equation}
C_{\mathrm{var}}(s,a)=
\begin{cases}
0, & a=0,\\
c_{\mathrm{PM}}\,j, & a=1,\\
c_{\mathrm{CM}}\,i, & a=2,\\
c_{\mathrm{CM}}\,i + c_{\mathrm{PM}}\,j, & a=3,
\end{cases}
\label{eq:Cvar}
\end{equation}
where $i$ and $j$ are the numbers of components serviced. Including the fixed setup cost $C_0$, which is incurred whenever maintenance is performed, the total maintenance cost is
\begin{equation}
C_{\mathrm{maint}}(s,a)=C_0\,\mathbf{1}_{\{a\neq 0\}}+C_{\mathrm{var}}(s,a).
\label{eq:Cmaint}
\end{equation}
Let $C_{\mathrm{fail}}\ge0$ denote the penalty incurred when the next state $s'$ lies in $\mathcal{S}_{\mathrm{down}}$. The cost of one transition, from decision state $s$ through post-decision state $\tilde{s}=g(s,a)$ and holding time $\tau$ to next state $s'$, is
\begin{equation}
C(s,a,\tau,s')=C_{\mathrm{maint}}(s,a)+c\big(g(s,a)\big)\,\tau+C_{\mathrm{fail}}\,\mathbf{1}_{\{s'\in\mathcal{S}_{\mathrm{down}}\}},
\label{eq:onestep}
\end{equation}
and the corresponding reward used by the learning algorithm is $r(s,a,\tau,s')=-C(s,a,\tau,s')\le0$.

\section{Double SMDP Q-learning}\label{sec6}
The maintenance policy is learned with a model-free, tabular reinforcement learning method. Dynamic programming requires the transition probabilities $p(s'\mid s,a)$ and the expected sojourn costs for every state--action pair. In load-sharing systems these quantities depend on degradation rates and load-redistribution effects that must be estimated from limited data and may be uncertain or nonstationary, and the system may be accessible only through a simulator or an operational data stream. Q-learning instead updates its action-value estimates directly from sampled transitions $(s,a,r,\tau,s')$, without access to the transition intensities, the jump probabilities, or the holding-time distribution; the same algorithm therefore applies unchanged to non-exponential sojourn times (Section~\ref{comparison}). Value iteration is used as a reference solution in the numerical study. 

The objective is a stationary policy that minimizes the long-run average cost rate. The learning algorithm optimizes the discounted SMDP criterion with continuous-time discount rate $\beta>0$, under which the optimal action-value function satisfies
\begin{equation}
Q^*(s,a)=\mathbb{E}\Big[r(s,a,\tau_m,Y_{m+1})+e^{-\beta\tau_m}\max_{a'\in\mathcal{A}(Y_{m+1})}Q^*(Y_{m+1},a')\;\Big|\;Y_m=s,\;a_m=a\Big],
\label{eq:bellman}
\end{equation}
with $V^*(s)=\max_{a\in\mathcal{A}(s)}Q^*(s,a)$, where $\tau_m$ and $Y_{m+1}$ follow \eqref{eq:controlled}.
In the learning process, entry into $\mathcal{S}_{\mathrm{down}}$ terminates the episode. Failure states therefore carry zero continuation value, and $C_{\mathrm{fail}}$ represents the full cost of a system failure.

The discount $e^{-\beta\tau}$ is applied over the realized elapsed time rather than per event. Longer sojourns therefore accumulate more operating cost and push future costs further away in real time. A fixed per-event factor would instead treat all transitions as equally long, which is inappropriate when load sharing makes sojourn durations state dependent. Because $\mathbb{E}[e^{-\beta\tau}\mid\tilde{s}]=\nu(\tilde{s})/(\nu(\tilde{s})+\beta)<1$, the Bellman operator in \eqref{eq:bellman} is a contraction and has a unique fixed point. A small rate, $\beta=0.01$ per unit time, is used so that future costs are only weakly discounted over typical sojourn durations. The discounted and average-cost criteria are related by the vanishing-discount result for semi-Markov decision chains \cite{dekker1991denumerable}: under the recurrence conditions of the model, $\lim_{\beta\downarrow0}\beta V^*_\beta(s)=g^*$, and a policy that is discounted-optimal for all sufficiently small $\beta$ is also average-cost optimal. Training under a discounted criterion while evaluating under the long-run average cost is standard practice in RL, where the discounted reward is typically treated as an approximation to the average reward \cite{dewanto2022examining}.

Standard Q-learning uses the same estimator both to select and to evaluate the maximizing action at the next state. When the estimates are noisy, this biases them upward, because actions with positive estimation errors are preferentially selected \cite{hasselt2010double}. The bias is relevant here because random deterioration events, stochastic sojourn times, and large failure penalties make the sampled targets highly variable, particularly near the failure boundary. Double Q-learning reduces this bias by maintaining two estimators, $Q^{(1)}$ and $Q^{(2)}$, and decoupling action selection from action evaluation at the next state $s'$. At each transition one table, chosen with probability $1/2$, is updated:
\begin{align}
a^*&=\arg\max_{a'\in\mathcal{A}(s')}Q^{(1)}(s',a'), \notag\\
Q^{(1)}(s,a)&\leftarrow Q^{(1)}(s,a)+\alpha_t\big[r+e^{-\beta\tau}Q^{(2)}(s',a^*)-Q^{(1)}(s,a)\big], \label{eq:dq1}\\
a^*&=\arg\max_{a'\in\mathcal{A}(s')}Q^{(2)}(s',a'), \notag\\
Q^{(2)}(s,a)&\leftarrow Q^{(2)}(s,a)+\alpha_t\big[r+e^{-\beta\tau}Q^{(1)}(s',a^*)-Q^{(2)}(s,a)\big]. \label{eq:dq2}
\end{align}
The learned policy, used for both evaluation and deployment, is greedy at the current state with respect to the sum of the two tables:
\begin{equation}
\pi(s)=\arg\max_{a\in\mathcal{A}(s)}\big[Q^{(1)}(s,a)+Q^{(2)}(s,a)\big].
\label{eq:policy}
\end{equation}
Algorithm~\ref{alg:double-smdp-ql} gives the complete procedure.

\begin{algorithm}[htbp]
\caption{Double SMDP Q-learning for load-sharing $k$-out-of-$n$ maintenance}
\label{alg:double-smdp-ql}
\begin{algorithmic}
\Require System and cost parameters, discount rate $\beta$, episodes $M$, maximum decision epochs per episode $H$, exploration schedule $\{\varepsilon_t\}$
\Ensure Policy $\pi(s)=\arg\max_{a\in\mathcal{A}(s)}\big[Q^{(1)}(s,a)+Q^{(2)}(s,a)\big]$
\State Initialize $Q^{(1)}(s,a)=Q^{(2)}(s,a)=0$ and $N(s,a)=0$ for all $s\in\mathcal{S}$, $a\in\mathcal{A}(s)$
\For{episode $=1$ \textbf{to} $M$}
  \State $s\gets(0,0)$
  \For{$m=1$ \textbf{to} $H$}

    \State $\triangleright$ \textbf{(1) Action selection ($\varepsilon_t$-greedy)}
    \State With probability $\varepsilon_t$ draw $a$ uniformly from $\mathcal{A}(s)$; otherwise $a\gets\arg\max_{a'\in\mathcal{A}(s)}\big[Q^{(1)}(s,a')+Q^{(2)}(s,a')\big]$
    \State $\triangleright$ \textbf{(2) Post-decision state:} $\tilde{s}\gets g(s,a)$ \Comment{\eqref{eq:g}}
    \State $\triangleright$ \textbf{(3) Holding time and next state}
    \State Compute $\nu(\tilde{s})$ \Comment{\eqref{eq:nu}}
    \State Sample $\tau\sim\mathrm{Exp}\big(\nu(\tilde{s})\big)$ and $s'$ with probability $q_{\tilde{s}\to s'}/\nu(\tilde{s})$
    \State $\triangleright$ \textbf{(4) Reward}
    \State $r\gets-\big[C_{\mathrm{maint}}(s,a)+c(\tilde{s})\,\tau+C_{\mathrm{fail}}\mathbf{1}_{\{s'\in\mathcal{S}_{\mathrm{down}}\}}\big]$ \Comment{\eqref{eq:onestep}}
    \State $\triangleright$ \textbf{(5) SMDP discount:} $d\gets e^{-\beta\tau}$
    \State $\triangleright$ \textbf{(6) Double Q update}
    \State $N(s,a)\gets N(s,a)+1$; \quad $\alpha_t\gets 1/N(s,a)$
    \If{$\mathrm{Uniform}(0,1)<1/2$}
      \State $a^*\gets\arg\max_{a'\in\mathcal{A}(s')}Q^{(1)}(s',a')$
      \State $Q^{(1)}(s,a)\gets Q^{(1)}(s,a)+\alpha_t\big[r+d\,Q^{(2)}(s',a^*)-Q^{(1)}(s,a)\big]$
    \Else
      \State $a^*\gets\arg\max_{a'\in\mathcal{A}(s')}Q^{(2)}(s',a')$
      \State $Q^{(2)}(s,a)\gets Q^{(2)}(s,a)+\alpha_t\big[r+d\,Q^{(1)}(s',a^*)-Q^{(2)}(s,a)\big]$
    \EndIf
    \State $\triangleright$ \textbf{(7) Transition and termination}
    \If{$s'\in\mathcal{S}_{\mathrm{down}}$}
      \State \textbf{break} \Comment{$Q^{(\cdot)}(s',\cdot)=0$ on $\mathcal{S}_{\mathrm{down}}$, so the target in step 6 reduces to $r$}
    \EndIf
    \State $s\gets s'$
  \EndFor
\EndFor
\State \Return $\pi$ as in \eqref{eq:policy}
\end{algorithmic}
\end{algorithm}

\section{Numerical case study}\label{sec7}
This section applies the proposed framework to a 3-out-of-6 parallel pumping system, typical of municipal water distribution, industrial cooling-water circulation, and energy infrastructure, where maintaining adequate service capacity is as important as preventing outright failure. Each pump is healthy (full rated capacity), degraded (reduced efficiency due to wear, vibration, or internal leakage), or failed, and at least three pumps must be non-failed for the system to operate. Capacity is normalized so that a healthy pump contributes one unit and a degraded pump $\rho=0.7$ units, and the system must meet a constant demand of $D=4$ units. With all six pumps healthy the capacity is 6, a 50\% margin over demand; a shortfall first arises when $\mathrm{Cap}(s)=(6-i-j)+0.7j<4$, that is, when $i+0.3j>2$. Table~\ref{tab:system_cost_parameters} lists the parameters. Section~\ref{Training} describes the training setup, Section~\ref{discussion} the learned policy and its convergence, Section~\ref{Interpretability} its threshold structure, and Section~\ref{comparison} the comparison with value iteration (VI) and heuristic policies.

\begin{table}[htbp]
\centering
\caption{System, cost, and learning parameters (base case)}
\label{tab:system_cost_parameters}
\small
\begin{tabular}{lll}
\toprule
Parameter & Value & Description\\
\midrule
$\lambda_{01}$ & 0.050 & Healthy $\to$ degraded rate (per unit time)\\
$\lambda_{02}$ & 0.025 & Healthy $\to$ failed (abrupt) rate (per unit time)\\
$\lambda_{12}$ & 0.070 & Degraded $\to$ failed rate (per unit time)\\
$\eta_{01},\eta_{12},\eta_{02}$ & 1.0, 1.0, 1.0 & Load-sensitivity exponents\\
$\rho=P_1/P_0$ & 0.7 & Degraded capacity ratio\\
$D$ & 4 & Demand (capacity units)\\
$C_{\mathrm{perf}}$ & 40 & Performance-loss cost per degraded unit per unit time\\
$C_{\mathrm{unmet}}$ & 800 & Penalty per unit of unmet demand per unit time\\
$c_{\mathrm{PM}}$ & 150 & PM cost per degraded unit restored\\
$c_{\mathrm{CM}}$ & 400 & CM cost per failed unit replaced\\
$C_0$ & 400 & Fixed setup cost per maintenance visit\\
$C_{\mathrm{fail}}$ & 100{,}000 & System failure penalty\\ 
$\beta$ & 0.01 & Continuous-time discount rate (per unit time)\\
\bottomrule
\end{tabular}
\end{table}

\subsection{Training setup}\label{Training}
The learning rate is $\alpha_t(s,a)=1/N(s,a)$, where $N(s,a)$ is the number of updates of the pair $(s,a)$. This Robbins--Monro schedule satisfies the standard stochastic-approximation conditions for tabular Q-learning: updates are large early and their variance diminishes as visits accumulate, which matters when failures are rare but costly. A small discount rate, $\beta=0.01$ per unit time, is used as a computational proxy for the average-cost objective. Actions are selected $\varepsilon$-greedily, with $\varepsilon$ decreasing linearly from 0.5 to 0.05 over training. 

Training uses 10{,}000 episodes, each terminating upon system failure or after 20{,}000 decision epochs, whichever occurs first; this horizon lets exploratory policies experience complete degradation--failure cycles. Policies are evaluated over $N_{\mathrm{eval}}=10{,}000$ episodes of 5{,}000 decision epochs, using a random-number stream separate from training, and 95\% confidence intervals are computed as $\pm1.96\,\sigma/\sqrt{N_{\mathrm{eval}}}$, where $\sigma$ is the standard deviation of episode returns. Convergence was assessed from the stabilization of the 100-episode moving-average return, the mean Q-value update magnitude, and the greedy policy during the final stage of training. All reported results correspond to one training realization (seed 42). Repeating the training with five further seeds, $\{0,1,2,3,4\}$, with all other settings fixed changed the mean evaluation cost by less than 0.8\%, indicating that the learned policy is robust to training randomness.

\subsection{Results and discussion}\label{discussion}
Under the above evaluation protocol, the learned policy achieves a mean discounted return of $-17{,}043.3\pm8.6$. Table~\ref{tab:optimal-policy} reports the action selected in each state. With no failed components, the policy does nothing until three components are degraded and then performs PM alone. With one failed component, it defers intervention until four components are degraded and then performs joint PM and CM. With two or more failed components, it intervenes immediately: CM alone when no component is degraded, and joint PM and CM otherwise. For example, in state $(2,1)$ the policy replaces both failed units and restores the degraded unit in a single visit, whereas in $(0,1)$ early PM is not economically justified.

\begin{table}[htbp]
\centering
\caption{Maintenance action selected by the learned policy in each state $(i,j)$}
\label{tab:optimal-policy}
\renewcommand{\arraystretch}{1.2}

\begin{tabular}{|c|c|c|c|c|c|c|c|}
\hline
\textbf{$i \backslash j$} & \textbf{$j=0$} & \textbf{$j=1$} & \textbf{$j=2$} & \textbf{$j=3$} & \textbf{$j=4$} & \textbf{$j=5$} & \textbf{$j=6$} \\
\hline
$i=0$ & 0 & 0 & 0 & 1 & 1 & 1 & 1 \\
\hline
$i=1$ & 0 & 0 & 0 & 0 & 3 & 3 & \cellcolor{gray!20}Inf \\
\hline
$i=2$ & 2 & 3 & 3 & 3 & 3 & \cellcolor{gray!20}Inf & \cellcolor{gray!20}Inf \\
\hline
$i=3$ & 2 & 3 & 3 & 3 & \cellcolor{gray!20}Inf & \cellcolor{gray!20}Inf & \cellcolor{gray!20}Inf \\
\hline
$i=4$ & \cellcolor{blue!10}Down & \cellcolor{blue!10}Down & \cellcolor{blue!10}Down & \cellcolor{gray!20}Inf & \cellcolor{gray!20}Inf & \cellcolor{gray!20}Inf & \cellcolor{gray!20}Inf \\
\hline
$i=5$ & \cellcolor{blue!10}Down & \cellcolor{blue!10}Down & \cellcolor{gray!20}Inf & \cellcolor{gray!20}Inf & \cellcolor{gray!20}Inf & \cellcolor{gray!20}Inf & \cellcolor{gray!20}Inf \\
\hline
$i=6$ & \cellcolor{blue!10}Down & \cellcolor{gray!20}Inf & \cellcolor{gray!20}Inf & \cellcolor{gray!20}Inf & \cellcolor{gray!20}Inf & \cellcolor{gray!20}Inf & \cellcolor{gray!20}Inf \\
\hline
\end{tabular}

\vspace{0.4em}
\parbox{0.95\linewidth}{\footnotesize
$i$ = number of failed components and $j$ = number of degraded components. Actions: 0 = do nothing; 1 = PM only; 2 = CM only; 3 = PM + CM (full restoration).\textit{Inf}: infeasible state $(i + j > 6)$ that are unreachable by definition and accumulate no visits. \textit{Down}: system failure state $(i > n-k = 3)$.}
\end{table}

Table~\ref{tab:visits} reports the empirical state's visitation frequencies observed during training. Visits are concentrated in low-degradation states. The most visited are $(0,0)$ and $(0,1)$, reflecting repeated restorations, while states near the failure boundary are visited orders of magnitude less often: the failure penalty and load-sharing acceleration lead the policy to intervene well before the $k$-out-of-$n$ threshold is approached.

\definecolor{headerblue}{RGB}{210,225,240}
\definecolor{lightgray}{RGB}{235,238,243}

\begin{table}[htbp]
\centering
\caption{Empirical state visitation frequencies at decision epochs during training}
\label{tab:visits}
\renewcommand{\arraystretch}{1.2}

\begin{tabular}{|c|c|c|c|c|c|c|c|}
\hline 
\textbf{$i \backslash j$} & \textbf{$j=0$} & \textbf{$j=1$} & \textbf{$j=2$} & \textbf{$j=3$} & \textbf{$j=4$} & \textbf{$j=5$} & \textbf{$j=6$} \\
\hline  											
$i=0$ & 23513223 & 15164268 & 8062160 & 3305065 & 532821 & 58440 & 1969 \\
\hline
$i=1$ & 9373819 & 10061388 & 5420242 & 338541 & 12891 & 547 & \cellcolor{gray!20}Inf \\
\hline 		
$i=2$ & 869292 & 181535 & 45336 & 5348 & 259 & \cellcolor{gray!20}Inf & \cellcolor{gray!20}Inf \\
\hline
$i=3$ & 43272 & 8142 & 1345 & 97 & \cellcolor{gray!20}Inf & \cellcolor{gray!20}Inf & \cellcolor{gray!20}Inf \\
\hline
$i=4$ &  \cellcolor{blue!10}Down &  \cellcolor{blue!10}Down  &  \cellcolor{blue!10}Down  & \cellcolor{gray!20}Inf & \cellcolor{gray!20}Inf & \cellcolor{gray!20}Inf & \cellcolor{gray!20}Inf \\
\hline

$i=5$ & \cellcolor{blue!10}Down & \cellcolor{blue!10}Down & \cellcolor{gray!20}Inf & \cellcolor{gray!20}Inf & \cellcolor{gray!20}Inf & \cellcolor{gray!20}Inf & \cellcolor{gray!20}Inf \\
\hline

$i=6$ & \cellcolor{blue!10}Down & \cellcolor{gray!20}Inf & \cellcolor{gray!20}Inf & \cellcolor{gray!20}Inf & \cellcolor{gray!20}Inf & \cellcolor{gray!20}Inf & \cellcolor{gray!20}Inf \\
\hline
\end{tabular}
\parbox{0.95\linewidth}{\footnotesize Number of decision epochs at which the system occupied state $(i,j)$, summed over all training episodes. Row, column, \textit{Inf}, and \textit{Down} conventions as in Table~\ref{tab:optimal-policy}. \textit{Down} states end the episode and therefore accumulate no decision-epoch visits.}
\end{table}

\begin{figure}
    \centering
    \includegraphics[width=0.7\linewidth]{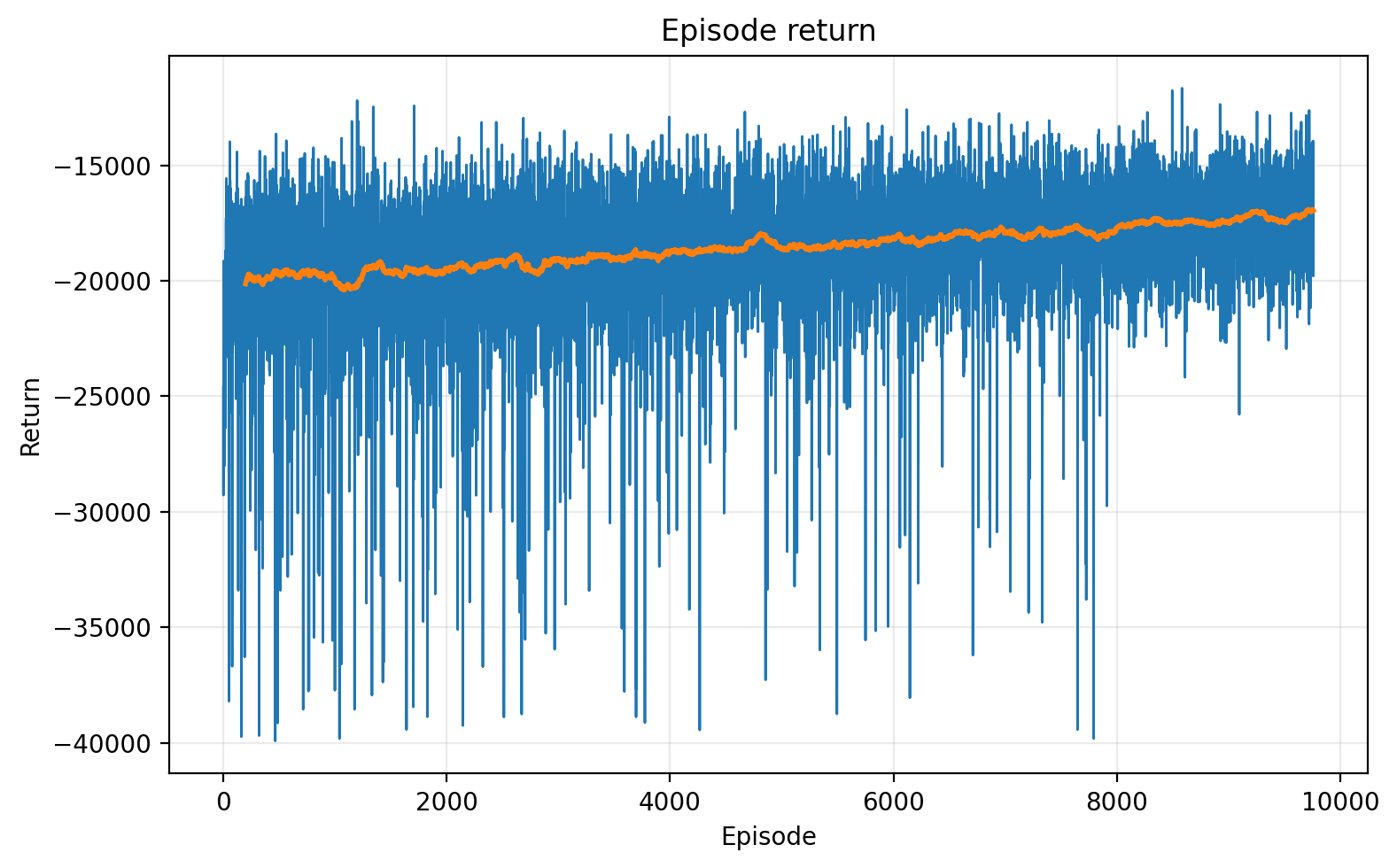}
    \caption{Learning curve of the Double SMDP Q-learning algorithm. Discounted episode returns ($r=-C\le0$; higher is better), raw (blue) and as a 100-episode moving average (orange).}    
    \label{fig:episode_return}
\end{figure}

Figure~\ref{fig:episode_return} shows the learning curve of the policy optimization. Individual episode returns vary widely because of stochastic degradation, random sojourn times, and occasional failures, but the moving average rises steadily, reflecting a decreasing expected cost. The variability that remains at the end of training reflects the randomness of the process rather than instability of the policy.
   
\begin{figure}
    \centering
    \includegraphics[width=0.8\linewidth]{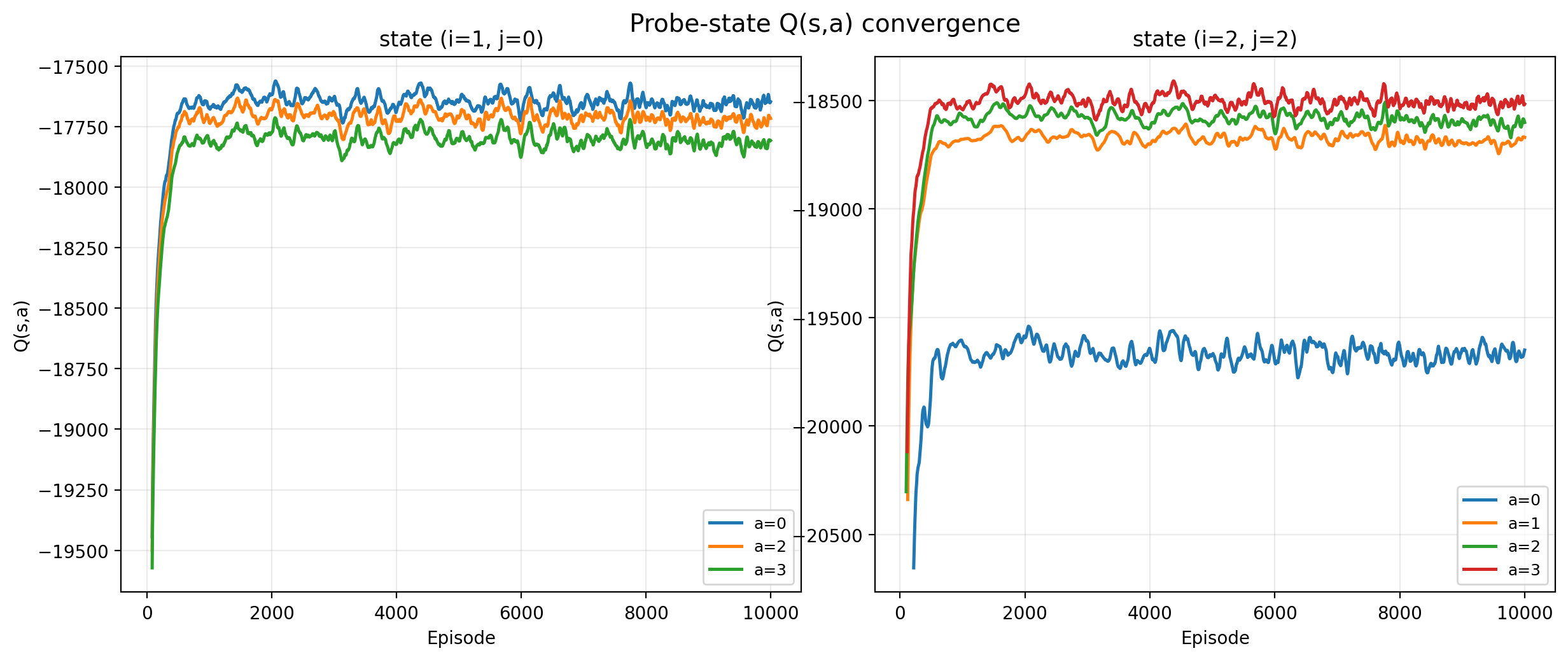}
    \caption{Convergence of the learned action-value functions $Q(s,a)$ for two interior states: $s=(1,0)$ (left) and $s=(2,2)$ (right).}
    \label{fig:state_converge}
\end{figure}

Figure~\ref{fig:state_converge} shows the action values for two interior states of the feasible state space where multiple maintenance actions compete, providing information on the dynamics of policy learning. Early estimates fluctuate strongly because of exploration and noisy targets, and they stabilize as the learning rate decays. 

In state $(1,0)$, do nothing has the highest value among the three admissible actions, followed by CM and full restoration, so immediate intervention is not justified with one failed and no degraded component. The small oscillations observed in the plateau region reflect stochastic variability in the simulated transitions and rewards, but the relative ranking of actions remains stable, suggesting that the learned policy at this state has converged to a consistent decision rule. In state $(2,2)$, do nothing is clearly dominated because of the high probability of system failure under load-sharing stress, while the three maintenance actions attain similar and much higher values, with full restoration selected. In both states the ranking of actions stabilizes after several thousand episodes.

\begin{figure}
    \centering
    \includegraphics[width=0.8\linewidth]{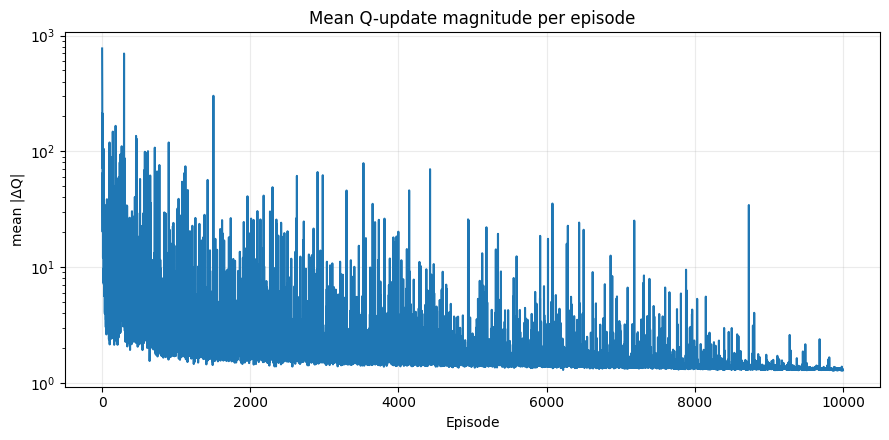}
    \caption{Mean absolute Q-value update per training episode (logarithmic scale)}
    \label{fig:Mean_Qupdate}
\end{figure}

Figure~\ref{fig:Mean_Qupdate} shows the mean absolute Q-value update per episode,
\[
|\mathcal{U}_t|^{-1}\sum_{(s,a)\in\mathcal{U}_t}|\Delta Q_t(s,a)|,
\]
where $\mathcal{U}_t$ is the set of state–action pairs updated during episode $t$. The update magnitude exhibits rapid decay during early training, indicating that the value function undergoes large corrections while the agent explores the state space and learns the coarse structure of the optimal policy. As training progresses, the update magnitudes decrease by more than two orders of magnitude and stabilize at a small positive level rather than converging to zero. This floor is expected due to stochastic holding times, random degradation transitions, and high-variance cost realizations near the failure boundary. Consequently, even when the Q-function is close to optimal, individual temporal-difference targets remain noisy, yielding small residual fluctuations in the updates. The stabilization of the mean update magnitude, together with the plateau of greedy policy evaluation performance and the structural stability of the learned policy, provides strong empirical evidence of convergence of the learning process.

\subsection{Threshold structure of the learned policy}\label{Interpretability}
For each failed count $i$, let $j^*(i)$ be the smallest degraded count at which the policy switches from do nothing to an active action. The learned thresholds are $j^*(0)=3$ (PM), $j^*(1)=4$ (PM and CM), and $j^*(2)=j^*(3)=0$ (CM when $j=0$, PM and CM otherwise), and failure states require full restoration. The pattern is non-monotone. A plausible explanation for the rise from 3 to 4 between $i=0$ and $i=1$ is the cost of the first active action: with one failed unit, intervention takes the form of joint PM and CM, which is more expensive than PM alone and is therefore deferred until more components have degraded. Once two components have failed, the system is close to the failure threshold and load-sharing acceleration makes further failures increasingly likely, so immediate intervention is optimal regardless of $j$. A single scalar threshold rule cannot represent this state-dependent structure. 

\subsection{Comparison with value iteration and baseline policies}\label{comparison}
The learned policy is compared with the policy obtained by VI on a discretized decision-time MDP (DTMDP) of the same system under full model knowledge. The DTMDP uses the same state space, actions, transition intensities, and cost parameters as the SMDP, but differs in how time enters the model: it advances in fixed time steps of length $\Delta=1$, with transition kernel $P(\Delta)=\exp(Q\Delta)$ and a fixed per-step discount. Q-learning, however, operates on the event-driven SMDP with sampled exponential sojourn times and the discount $e^{-\beta\tau}$. VI was iterated until $\max_{s}|V_{r+1}(s)-V_r(s)|<10^{-6}$. Both policies are then evaluated with the same simulator and Monte Carlo protocol, so the comparison measures the empirical performance difference between the learned SMDP policy and the model-based DTMDP reference policy rather than an SMDP optimality gap. Their close performance and high policy agreement support the practical effectiveness of the proposed approach. The scaling study in Section~\ref{scalability} complements this comparison by applying both methods to the same DTMDP, so that the gap there (0.45--1.02\%) reflects only the error of learning from samples.

\subsubsection{Policy agreement and performance}\label{convergence}
The two policies differ in only two of the 22 operational states (90.9\% agreement): in $(2,1)$ and $(3,1)$, both of which VI selects CM and Q-learning selects PM and CM (Table~\ref{tab:VI_policy}). Table~\ref{tab:learned_qvalue_gaps} shows that VI itself values the two actions almost equally in these states, with relative gaps of 0.0128\% and 0.0125\%. The absolute gaps coincide because, from either state, the two actions lead to the same post-decision states, $(0,1)$ and $(0,0)$; the action values at $(3,1)$ therefore differ from those at $(2,1)$ only by the additional CM cost $c_{\mathrm{CM}}=400$. The disagreements thus lie on an action-switching boundary and do not reflect a substantive difference in policy structure.
\begin{table}[htbp]
\centering
\caption{Maintenance action selected by VI on the DTMDP approximation of the same system}
\label{tab:VI_policy}
\renewcommand{\arraystretch}{1.2}
\begin{tabular}{|c|c|c|c|c|c|c|c|}
\hline
\textbf{$i \backslash j$} & \textbf{$j=0$} & \textbf{$j=1$} & \textbf{$j=2$} & \textbf{$j=3$} & \textbf{$j=4$} & \textbf{$j=5$} & \textbf{$j=6$} \\
\hline
$i=0$ & 0 & 0 & 0 & 1 & 1 & 1 & 1 \\
\hline
$i=1$ & 0 & 0 & 0 & 0 & 3 & 3 & \cellcolor{gray!20}Inf \\
\hline
$i=2$ & 2 & \cellcolor{lightyellow}2 & 3 & 3 & 3 & \cellcolor{gray!20}Inf & \cellcolor{gray!20}Inf \\
\hline
$i=3$ & 2 & \cellcolor{lightyellow}2 & 3 & 3 & \cellcolor{gray!20}Inf & \cellcolor{gray!20}Inf & \cellcolor{gray!20}Inf \\
\hline
$i=4$ & \cellcolor{blue!10}Down & \cellcolor{blue!10}Down & \cellcolor{blue!10}Down & \cellcolor{gray!20}Inf & \cellcolor{gray!20}Inf & \cellcolor{gray!20}Inf & \cellcolor{gray!20}Inf \\
\hline
$i=5$ & \cellcolor{blue!10}Down & \cellcolor{blue!10}Down & \cellcolor{gray!20}Inf & \cellcolor{gray!20}Inf & \cellcolor{gray!20}Inf & \cellcolor{gray!20}Inf & \cellcolor{gray!20}Inf \\
\hline
$i=6$ & \cellcolor{blue!10}Down & \cellcolor{gray!20}Inf & \cellcolor{gray!20}Inf & \cellcolor{gray!20}Inf & \cellcolor{gray!20}Inf & \cellcolor{gray!20}Inf & \cellcolor{gray!20}Inf \\
\hline
\end{tabular}
\vspace{0.4em}
\parbox{0.95\linewidth}{\footnotesize Conventions as in Table~\ref{tab:optimal-policy}; Highlighted cells mark the states in which the policies differ: in $(2,1)$ and $(3,1)$ VI selects action 2 and Q-learning selects action 3.}
\end{table}
Table~\ref{tab:episodic_performance} compares the two policies with four heuristics. VI and Q-learning achieve returns of $-16{,}862.7\pm8.4$ and $-17{,}043.3\pm8.6$ with no failures respectively. The approximately 1\% difference in return is accompanied by higher maintenance and lower operating costs under Q-learning, consistent with the additional PM in the two disagreement states. The random policy fails in 37\% of episodes, Always-PM fails in every episode because failed components are never replaced, and Always-CM and Always-Full avoid failure only at excessive maintenance cost.
\begin{table}[htbp]
\centering
\caption{VI action values at the states where the VI and Q-learning (QL) policies differ}
\label{tab:learned_qvalue_gaps}
\small
\setlength{\tabcolsep}{5.2pt}
\begin{tabular}{ccccccc}
\toprule
State & VI action & QL action & $Q_{\mathrm{VI}}(s,a_{\mathrm{VI}})$ & $Q_{\mathrm{VI}}(s,a_{\mathrm{QL}})$ & $\Delta_{\mathrm{VI}}(s)$ & Relative gap (\%)\\
\midrule
$(2,1)$ & CM & PM+CM & $-18{,}219.86$ & $-18{,}222.19$ & 2.33 & 0.0128\\
$(3,1)$ & CM & PM+CM & $-18{,}619.86$ & $-18{,}622.19$ & 2.33 & 0.0125\\
\bottomrule
\end{tabular}

\vspace{0.4em}
\parbox{\linewidth}{\footnotesize $\Delta_{\mathrm{VI}}(s)=Q_{\mathrm{VI}}(s,a_{\mathrm{VI}})-Q_{\mathrm{VI}}(s,a_{\mathrm{QL}})$; relative gap $=100\,\Delta_{\mathrm{VI}}(s)/|Q_{\mathrm{VI}}(s,a_{\mathrm{VI}})|$.}
\end{table}

\begin{figure}[htbp]
\centering
\includegraphics[width=0.75\linewidth]{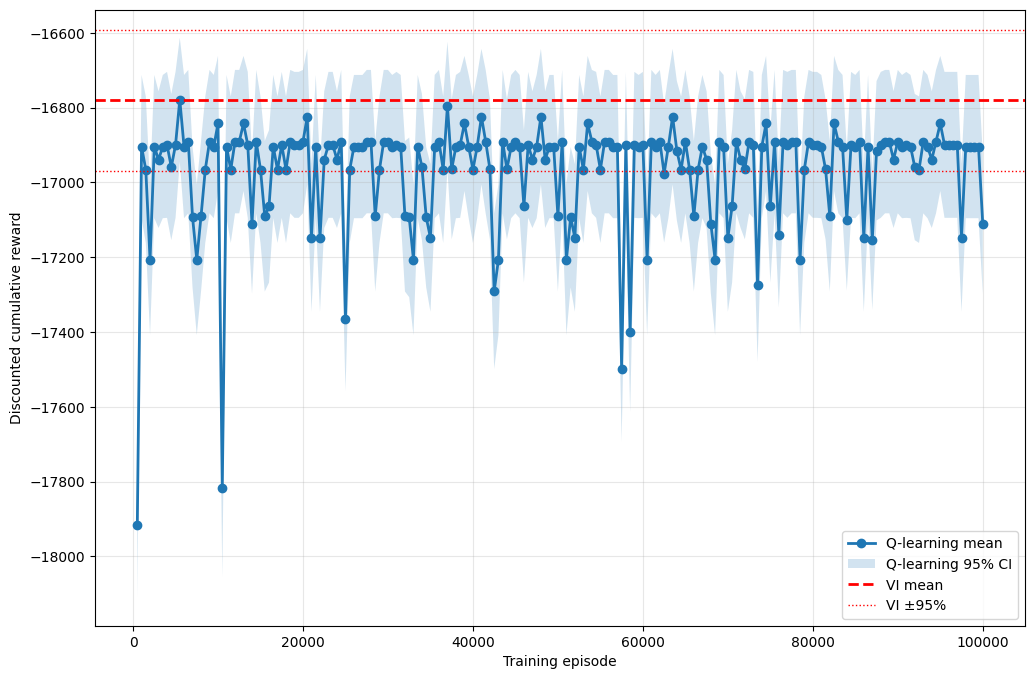}
\caption{Policy quality during training. Mean discounted return of the greedy policy at each checkpoint (500 evaluation episodes; shaded band: 95\% CI). Dashed red line and dotted band: mean return and 95\% CI of the VI policy under the same protocol.}
\label{fig:disc}
\end{figure}

\begin{table}[htbp]
\centering
\caption{Performance of the VI, Q-learning, and heuristic policies over 10{,}000 evaluation episodes of 5{,}000 decision epochs}
\label{tab:episodic_performance}
\small
\setlength{\tabcolsep}{4pt}
\begin{tabular}{lcccccc}
\toprule
Method & \makecell{Mean return\\$\pm$ 95\% CI} & \makecell{Fail\\prob.} & \makecell{Avg.\\length} & \makecell{Maint.\\cost} & \makecell{Operating\\cost} & \makecell{Fail\\cost}\\
\midrule
VI & $-16{,}862.7\pm8.4$ & 0.0000 & 5{,}000 & 723{,}492 & 153{,}042 & 0\\
Q-learning & $-17{,}043.3\pm8.6$ & 0.0000 & 5{,}000 & 752{,}411 & 128{,}263 & 0\\
Random & $-23{,}500.7\pm33.6$ & 0.3717 & 3{,}996 & 898{,}963 & 25{,}119 & 37{,}173\\
Always PM & $-85{,}652.7\pm44.2$ & 1.0000 & 26.7 & 2{,}797 & 6{,}904 & 100{,}000\\
Always CM & $-20{,}348.5\pm10.1$ & 0.0000 & 5{,}000 & 917{,}909 & 149{,}764 & 0\\
Always Full & $-28{,}204.3\pm14.1$ & 0.0000 & 5{,}000 & 1{,}424{,}610 & 0 & 0\\
\bottomrule
\end{tabular}

\vspace{0.4em}
\parbox{\linewidth}{\footnotesize \textit{Mean return}: discounted cumulative reward per episode ($r=-C\le0$). \textit{Fail prob.}: fraction of episodes reaching a failure state ($i>n-k$) before the horizon. \textit{Avg.\ length}: mean episode length in decision epochs. \textit{Maint.}, \textit{Operating}, and \textit{Fail cost}: mean cumulative cost components per episode. 
}
\end{table}
Figure~\ref{fig:disc} tracks policy quality during training. At each checkpoint the greedy policy is frozen and evaluated over 500 episodes, and its mean return is compared with that of the VI policy under the same protocol. The learned policy enters and then remains within the performance range of the VI benchmark, which confirms the correctness of the implementation. At 500 evaluation episodes the confidence bands overlap, and the remaining difference of about 1\% is resolved only with the 10{,}000 episodes of Table~\ref{tab:episodic_performance}. The comparison does not suggest that Q-learning outperforms VI when the model is known, but that it reaches comparable performance from simulator interaction alone, which makes it a suitable model-free alternative when the transition model is unknown, changing, or too costly to enumerate.

\subsubsection{Computational burden and scalability}\label{Computational}\label{scalability}
Each VI sweep updates every state-action pair using the full transition model, so the cost of VI is $O(N_{\mathrm{VI}}|\mathcal{S}||\mathcal{A}|\bar d)$, where $N_{\mathrm{VI}}$ is the number of iterations and $\bar d$ the average number of successor states per pair. Because the kernel $P(\Delta)=\exp(Q\Delta)$ is generally dense, $\bar d$ grows with $|\mathcal{S}|$, and the state space itself grows quadratically, $|\mathcal{S}|=(n+1)(n+2)/2=O(n^2)$. Q-learning instead performs one local update per sampled transition. Its cost is proportional to the number of samples, its memory requirement is $O(|\mathcal{S}||\mathcal{A}|)$, and it concentrates computation on the states actually visited, which also provides a basis for function approximation.

\begin{figure}[htbp]
\centering
\begin{subfigure}[t]{0.49\linewidth}
  \centering
  \includegraphics[width=\linewidth]{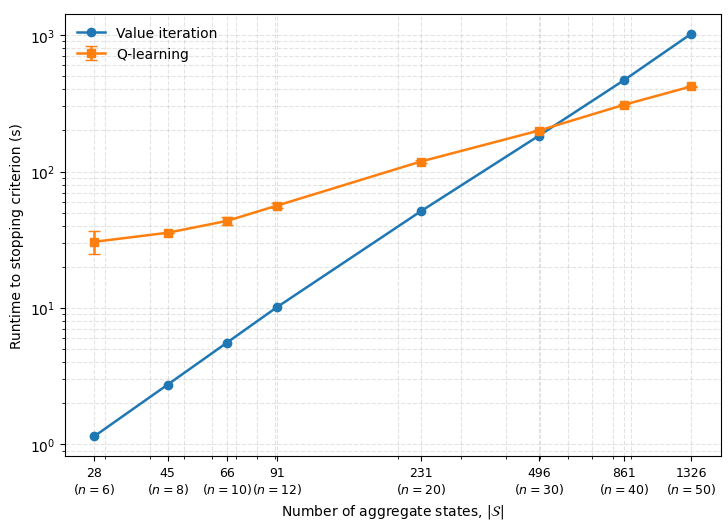}
  \caption{}
  \label{fig:scalability_runtime}
\end{subfigure}\hfill
\begin{subfigure}[t]{0.49\linewidth}
  \centering
  \includegraphics[width=\linewidth]{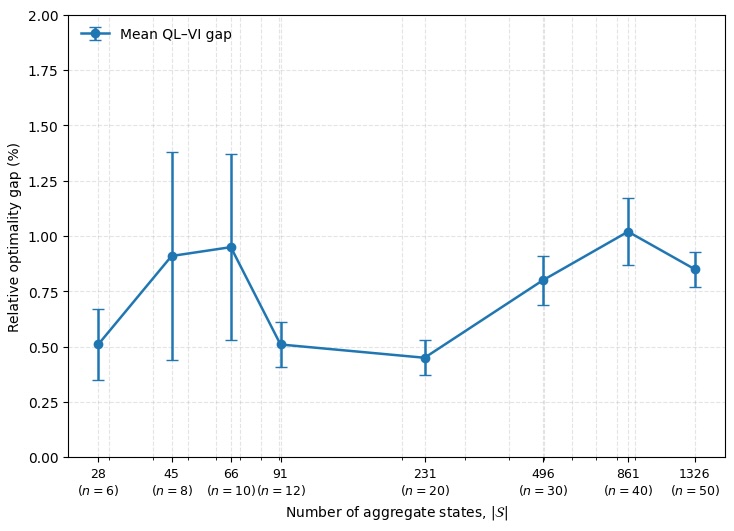}
  \caption{}
  \label{fig:scalability_gap}
\end{subfigure}
\caption{Scalability of VI on the DTMDP and Q-learning. (a) Runtime to each method's stopping criterion. (b) Relative QL--VI gap (mean $\pm$ standard error over five seeds).}
\label{fig:scalability}
\end{figure}

To quantify this, we consider $n\in\{6,8,10,12,20,30,40,50\}$ with $k=n/2$ and $D=2n/3$, which preserves the base-case proportions; $|\mathcal{S}|$ increases from 28 to 1{,}326. Both methods are applied to the same DTMDP formulation, so that differences in runtime and cost reflect the solution method alone. VI was iterated to the tolerance above, with at most 20{,}000 iterations. Q-learning was run with five seeds for at most 100{,}000 episodes of at most 5{,}000 decision epochs, and each run was stopped once the greedy policy remained within 5\% of the VI cost for three consecutive evaluation checkpoints. This experiment evaluates whether the sample-based Q-learning method can maintain near-optimal policy quality as the state space grows while avoiding explicit use of the full transition kernel during training. Figure~\ref{fig:scalability}(a) shows that VI is much faster for small instances (1.15~s at $n=6$, versus $55.56\pm5.81$~s for Q-learning), as expected given its access to the complete model. However, its runtime increases steeply, to 183.10~s at $n=30$, 468.30~s at $n=40$, and 1{,}018.90~s at $n=50$. The runtimes become comparable near $n=30$, and Q-learning reaches its stopping criterion faster for $n=40$ and $n=50$. A key question is whether this computational advantage comes at the cost of
solution quality. Figure~\ref{fig:scalability}(b) reports the relative gap $100\,(J^{\mathrm{QL}}-J^{\mathrm{VI}})/J^{\mathrm{VI}}$, where $J^{\mathrm{VI}}$ and $J^{\mathrm{QL}}$ are the expected costs of the two policies under the same Monte Carlo evaluation protocol. Across all tested system sizes, the mean gap remains between 0.45\% and 1.02\%, with no systematic increase in $n$, and is $0.85\%\pm0.08\%$ at $n=50$ (mean $\pm$ standard error over five seeds); all five seeds met the stopping criterion at every size. These results show that Q-learning preserves near-optimal policy quality as the aggregate state space increases by more than an order of magnitude. The comparison does not imply that Q-learning is universally faster than VI for small, fully specified tabular models. Rather, it demonstrates that the sample-based method maintains optimality gaps of approximately \(1\%\) on substantially larger instances while its runtime grows more moderately than that of the explicit model-based VI implementation.

\subsubsection{Model requirements}\label{requirements}
VI requires the transition model while in practice the rates $\lambda_{01}$, $\lambda_{02}$, and $\lambda_{12}$ are estimated from limited data and may be uncertain, nonstationary (due to aging, environment, or seasonality), or dependent on unmodeled covariates, and the system may be observable only through a simulator or field data. Q-learning requires only sampled transitions $(s,a,r,\tau,s')$ that can be updated online as data accumulate and does not require explicit knowledge of the transition kernel $P(s' \mid s, a)$. A second distinction concerns the holding times which are modeled exponentially here. The exponential assumption, however, belongs to the degradation model rather than to the SMDP formulation or the algorithm: the Bellman equation, reward structure, and update rule are unchanged for any sojourn distribution, and Q-learning uses only the realized $\tau$. VI instead needs the Laplace transform $\mathbb{E}[e^{-\beta\tau}] = \tilde{f}_\tau(\beta)$ in closed form, which is available for exponential distribution but unavailable for empirically specified distributions and would require numerical quadrature, phase-type approximation, or discretization. In load-sharing reliability systems, transition intensities are typically uncertain, time-varying, and estimated from limited data. In summary, VI is the natural benchmark when the transition kernel is fully known and enumerable and the holding-time distribution has a closed-form Laplace transform, whereas the model-free method remains applicable when these conditions fail.
\subsection{Sensitivity analysis}\label{Sensitivity}
A sensitivity analysis of the proposed optimization model is conducted to investigate
the effect of various parameters on the results. This section examines how the learned policy and its performance respond to the transition rates, the load-sharing intensity, the maintenance costs, and the degraded-capacity ratio. Each parameter is varied with all others fixed at the base values of Table~\ref{tab:system_cost_parameters}, except the PM and CM costs, which are varied jointly on a $3\times3$ grid. For each scenario, the policy is retrained with the settings of Section~\ref{Training} and evaluated by simulation. The long-run average cost rate $g$ is estimated from 1{,}000 renewal cycles, where a renewal is a return to the all-healthy state $(0,0)$, and the PM and CM rates are the numbers of PM and CM actions per unit time. 
No system failure occurred in any scenario.

\subsubsection{Transition rates}\label{Transrates}
Table~\ref{tab:sensitivity_transition_rates} scales each baseline degradation transition rate by factors between 0.5 and 1.5. Increasing any rate raises the long-run cost, but the mechanisms differ. A higher $\lambda_{01}$ accelerates deterioration: the PM rate more than triples (0.025 to 0.094) and the mean cycle shortens from 60.4 to 21.3 time units. A higher $\lambda_{02}$ mainly increases corrective activity (CM rate 0.075 to 0.134) and produces the largest cost increase, from 141.6 to 209.0, so abrupt failures of healthy units are the most costly mode of deterioration. A higher $\lambda_{12}$ shifts maintenance from preventive to corrective actions, as degraded units fail more often before PM is applied, and increases the mean cycle.

\begin{table}[htbp]
\centering
\caption{Sensitivity to the transition rates}
\label{tab:sensitivity_transition_rates}
\small
\begin{tabular}{lccccc}
\toprule
Scenario & $g\pm$ SE & Renewal rate & Mean cycle & PM rate & CM rate\\
\midrule
\textbf{Base case} & $\mathbf{175.44\pm0.012}$ & \textbf{0.03340} & \textbf{29.94} & \textbf{0.0591} & \textbf{0.1045}\\
$\lambda_{01}\times0.5$ & $147.24\pm0.016$ & 0.01655 & 60.42 & 0.0248 & 0.0965\\
$\lambda_{01}\times0.8$ & $164.73\pm0.018$ & 0.02711 & 36.89 & 0.0453 & 0.1017\\
$\lambda_{01}\times0.9$ & $170.16\pm0.017$ & 0.03034 & 32.96 & 0.0522 & 0.1031\\
$\lambda_{01}\times1.2$ & $185.73\pm0.017$ & 0.03916 & 25.54 & 0.0729 & 0.1069\\
$\lambda_{01}\times1.5$ & $200.71\pm0.018$ & 0.04694 & 21.31 & 0.0936 & 0.1103\\
$\lambda_{02}\times0.5$ & $141.56\pm0.015$ & 0.02616 & 38.22 & 0.0563 & 0.0749\\
$\lambda_{02}\times0.8$ & $161.97\pm0.016$ & 0.03068 & 32.59 & 0.0579 & 0.0927\\
$\lambda_{02}\times0.9$ & $168.71\pm0.017$ & 0.03207 & 31.18 & 0.0585 & 0.0986\\
$\lambda_{02}\times1.2$ & $188.88\pm0.018$ & 0.03596 & 27.81 & 0.0603 & 0.1163\\
$\lambda_{02}\times1.5$ & $209.04\pm0.019$ & 0.03945 & 25.35 & 0.0621 & 0.1340\\
$\lambda_{12}\times0.5$ & $161.41\pm0.016$ & 0.03841 & 26.04 & 0.0670 & 0.0866\\
$\lambda_{12}\times0.8$ & $170.17\pm0.017$ & 0.03540 & 28.25 & 0.0623 & 0.0977\\
$\lambda_{12}\times0.9$ & $172.86\pm0.017$ & 0.03440 & 29.07 & 0.0607 & 0.1011\\
$\lambda_{12}\times1.2$ & $180.30\pm0.018$ & 0.03148 & 31.76 & 0.0559 & 0.1108\\
$\lambda_{12}\times1.5$ & $186.94\pm0.018$ & 0.02877 & 34.76 & 0.0514 & 0.1194\\
\bottomrule
\end{tabular}

\vspace{0.4em}
\parbox{\linewidth}{\footnotesize $g$: long-run average cost rate. Renewal rate: returns to $(0,0)$ per unit time; mean cycle: its reciprocal. PM and CM rates: actions per unit time. The base case is shown in bold.}
\end{table}

\subsubsection{Load-sharing intensity}\label{Load-intensity}
The load-sharing exponent $\eta$ controls how strongly failure rates of surviving components increase as failures accumulate. To vary the strength of load sharing, the three exponents are set equal, $\eta_{01}=\eta_{12}=\eta_{02}=\eta$, with $\eta=0$ corresponding to no load sharing (Table~\ref{tab:sensitivity_eta}). As $\eta$ increases from 0 to 2, the cost rate rises from 166.0 to 183.8 and the mean return decreases monotonically, because stronger load redistribution accelerates the deterioration of the surviving components. 

\begin{figure}[htbp]
\centering
\includegraphics[width=0.75\linewidth]{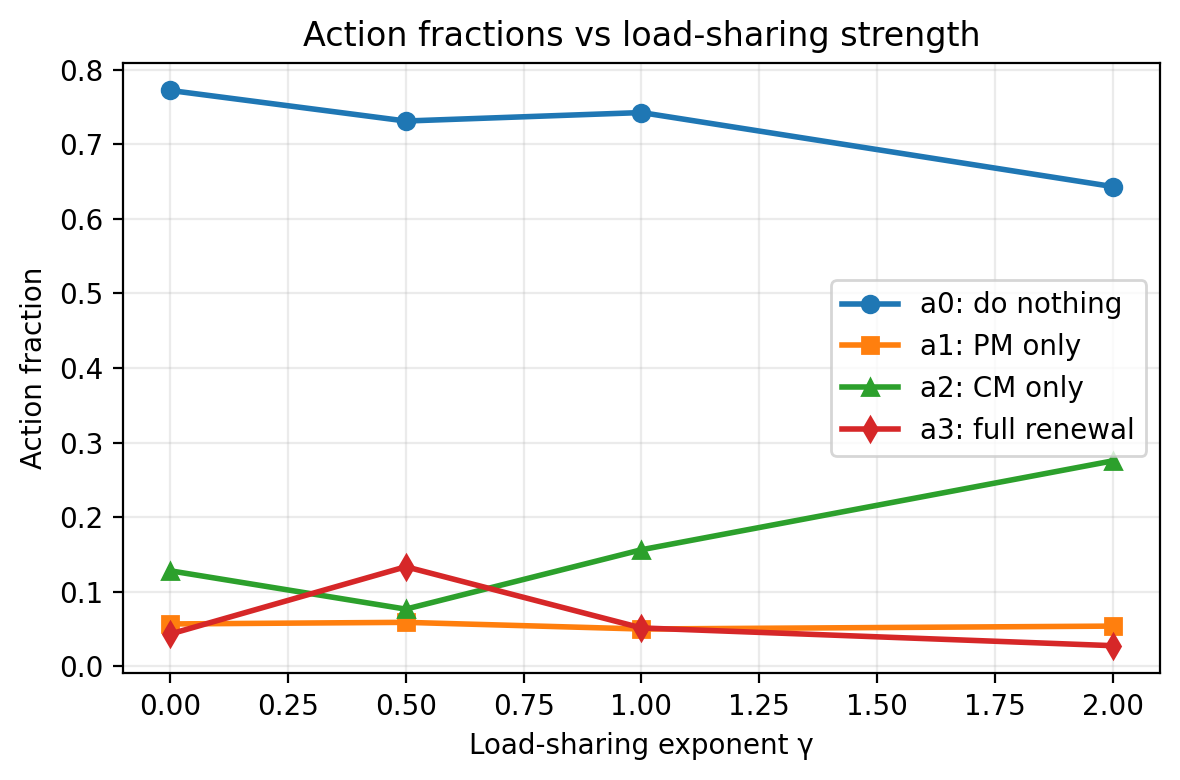}
\caption{Share of decision epochs at which each action is selected, for different load-sharing exponents $\eta$.}
\label{fig:action_frac}
\end{figure}

\begin{table}[htbp]
\centering
\caption{Sensitivity to the load-sharing exponent $\eta$}
\label{tab:sensitivity_eta}
\small
\setlength{\tabcolsep}{4.0pt}
\begin{tabular}{clcccc}
\toprule
$\eta$ & Load sharing & Mean return $\pm$ SE & $g\pm$ SE & \makecell{Renewal\\rate} & \makecell{Mean\\cycle}\\
\midrule
0.0 & None & $-15{,}984.8\pm71.5$ & $165.98\pm0.010$ & 0.02410 & 41.49\\
0.5 & Weak & $-16{,}496.7\pm75.1$ & $170.42\pm0.011$ & 0.06212 & 16.10\\
\textbf{1.0} & \textbf{Proportional (base)} & $\mathbf{-17{,}043.3\pm8.6}$ & $\mathbf{175.44\pm0.011}$ & \textbf{0.03340} & \textbf{29.94}\\
2.0 & Strong & $-17{,}878.2\pm88.6$ & $183.79\pm0.013$ & 0.02957 & 33.82\\
\bottomrule
\end{tabular}

\vspace{0.4em}
\parbox{\linewidth}{\footnotesize $\eta_{01}=\eta_{12}=\eta_{02}=\eta$. Metrics as in Table~\ref{tab:sensitivity_transition_rates}. The base case is shown in bold.}
\end{table}
Figure~\ref{fig:action_frac} shows the share of decision epochs at which each action is selected. Doing nothing remains the most frequent action, at roughly two-thirds to three-quarters of decisions, but its share falls at $\eta=2$ as the policy intervenes more often. The PM-only share remains nearly constant, while the CM-only share increases substantially with larger values of $\eta$ when failures strongly accelerate the deterioration of the survivors, failed units are replaced promptly. The cycle length is non-monotone in $\eta$, at 16.1 time units for $\eta=0.5$ compared with 29.9 for $\eta=1$. This coincides with a peak in full restorations at $\eta=0.5$, where the learned policy restores the whole system in some intermediate-damage states instead of repairing it partially. At higher $\eta$ the policy relies more on CM, and the cycle lengthens again.

\subsubsection{Maintenance costs}\label{Cost_parameters}
\begin{figure}[htbp]
\centering
\includegraphics[width=0.75\linewidth]{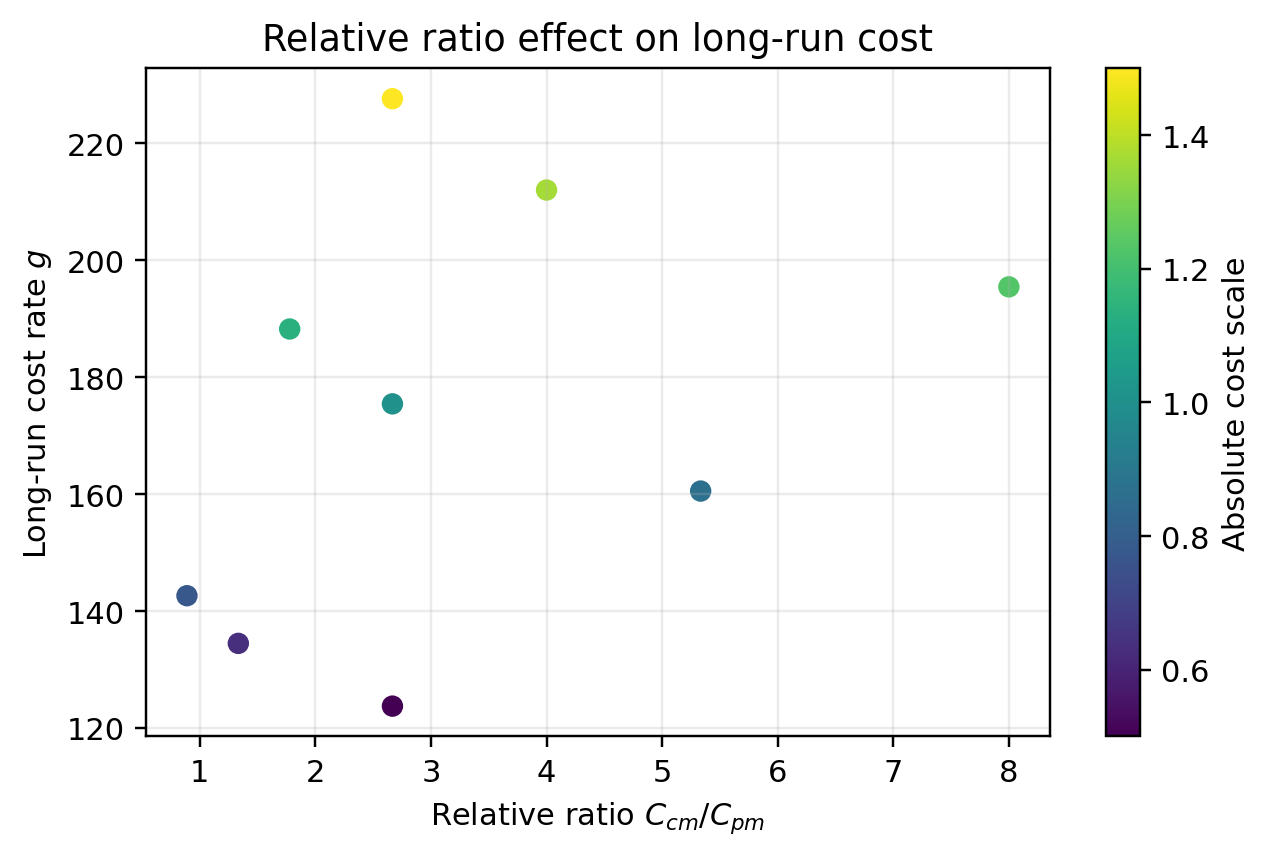}
\caption{Long-run average cost rate $g$ against the cost ratio $\kappa$ for the nine cost scenarios; colour indicates the absolute cost scale.}
\label{fig:Relative_ratio}
\end{figure}

Tables~\ref{tab:sensitivity_pm_cm} and~\ref{tab:action_fraction_pm_cm} report the performance and the action mix when the PM and CM costs are scaled by 0.5, 1.0, and 1.5. As the CM multiplier increases, both the discounted return and the long-run cost rate deteriorate substantially, reflecting the growing penalty associated with failure-driven repairs. In contrast, increasing the PM multiplier suppresses preventive interventions and can sharply lengthen the renewal cycle. The effect is most pronounced in the case $(1.5,0.5)$, where the PM rate becomes negligible and the mean cycle length reaches approximately 498 time units: when preventive maintenance is relatively expensive and corrective maintenance inexpensive, the policy largely abandons preventive intervention in favor of a corrective strategy. More broadly, lower PM costs encourage more frequent preventive or renewal actions, whereas higher PM costs or lower CM costs push the policy towards delayed, corrective responses. Increasing both costs together worsens performance monotonically, from $g=123.7$ at $(0.5,0.5)$ to $g=227.6$ at $(1.5,1.5)$, as expected since interventions become more expensive. The overall cost level is governed mainly by the absolute costs, in particular the CM cost: averaged over the PM multipliers, $g$ is about 134, 175, and 212 for CM multipliers of 0.5, 1.0, and 1.5. The three scenarios with the same ratio $\kappa=c_{\mathrm{CM}}/c_{\mathrm{PM}}=2.67$ span almost the full range of costs, from 123.7 to 227.6, therefore the ratio alone does not determine performance (Fig~\ref{fig:Relative_ratio}). The ratio does, however, shape the action mix (Table~\ref{tab:action_fraction_pm_cm}). When PM is relatively expensive ($\kappa<2$), PM-only actions almost disappear (at most 0.3\% of decisions) and CM-only actions are frequent, reaching 28.7\% at $\kappa=0.89$. For $\kappa\ge2.67$, PM-only actions reappear and CM-only actions become less frequent, although not monotonically. For each PM cost level, full restorations are most frequent at the highest CM cost, consistent with their role in avoiding expensive corrective repairs. Doing nothing remains the most frequent action in every scenario (63--81\% of decisions), with no systematic trend in $\kappa$. These shifts can be abrupt: at a PM multiplier of 0.5, raising the CM multiplier from 1.0 to 1.5 increases the PM-only share from 1.9\% to 14.8\%. Accurate estimation of the relative maintenance costs is therefore important for the structure of the policy, even though the overall cost level is driven mainly by their absolute values.

\begin{table}[htbp]
\centering
\caption{Performance under varying PM and CM cost multipliers}
\label{tab:sensitivity_pm_cm}
\small
\setlength{\tabcolsep}{3.7pt}
\begin{tabular}{cccccccc}
\toprule
\makecell{PM\\mult.} & \makecell{CM\\mult.} & \makecell{Mean return\\$\pm$ SE} & $g\pm$ SE & \makecell{Renewal\\rate} & \makecell{Mean\\cycle} & \makecell{PM\\rate} & \makecell{CM\\rate}\\
\midrule
0.5 & 0.5 & $-12{,}026\pm53.2$ & $123.74\pm0.008$ & 0.05879 & 17.01 & 0.115 & 0.095\\
0.5 & 1.0 & $-15{,}544\pm76.3$ & $160.52\pm0.011$ & 0.07288 & 13.72 & 0.095 & 0.106\\
0.5 & 1.5 & $-18{,}962\pm103.5$ & $195.45\pm0.015$ & 0.08675 & 11.53 & 0.146 & 0.099\\
1.0 & 0.5 & $-12{,}986\pm53.6$ & $134.47\pm0.008$ & 0.04628 & 21.61 & 0.048 & 0.113\\
\textbf{1.0} & \textbf{1.0} & $\mathbf{-17{,}043.3\pm8.6}$ & $\mathbf{175.44\pm0.011}$ & \textbf{0.03340} & \textbf{29.94} & \textbf{0.059} & \textbf{0.104}\\
1.0 & 1.5 & $-20{,}568\pm105.0$ & $212.01\pm0.015$ & 0.06107 & 16.38 & 0.120 & 0.098\\
1.5 & 0.5 & $-13{,}599\pm55.4$ & $142.62\pm0.008$ & 0.00201 & 497.80 & 0.002 & 0.147\\
1.5 & 1.0 & $-18{,}095\pm78.4$ & $188.24\pm0.011$ & 0.01923 & 51.99 & 0.022 & 0.122\\
1.5 & 1.5 & $-22{,}021\pm108.6$ & $227.63\pm0.015$ & 0.03521 & 28.40 & 0.062 & 0.110\\
\bottomrule
\end{tabular}

\vspace{0.4em}
\parbox{\linewidth}{\footnotesize Metrics as in Table~\ref{tab:sensitivity_transition_rates}. The base case is shown in bold.}
\end{table}

\begin{table}[htbp]
\centering
\caption{Action mix under varying PM and CM cost multipliers}
\label{tab:action_fraction_pm_cm}
\small
\setlength{\tabcolsep}{4pt}
\begin{tabular}{ccccccccc}
\toprule
PM mult. & CM mult. & $c_{\mathrm{PM}}$ & $c_{\mathrm{CM}}$ & $\kappa$ & $a=0$ & $a=1$ & $a=2$ & $a=3$\\
\midrule
0.5 & 0.5 & 75 & 200 & 2.67 & 0.626 & 0.166 & 0.074 & 0.134\\
0.5 & 1.0 & 75 & 400 & 5.33 & 0.805 & 0.019 & 0.085 & 0.091\\
0.5 & 1.5 & 75 & 600 & 8.00 & 0.698 & 0.148 & 0.005 & 0.149\\
1.0 & 0.5 & 150 & 200 & 1.33 & 0.761 & 0.002 & 0.151 & 0.086\\
\textbf{1.0} & \textbf{1.0} & \textbf{150} & \textbf{400} & \textbf{2.67} & \textbf{0.742} & \textbf{0.050} & \textbf{0.156} & \textbf{0.051}\\
1.0 & 1.5 & 150 & 600 & 4.00 & 0.666 & 0.152 & 0.085 & 0.097\\
1.5 & 0.5 & 225 & 200 & 0.89 & 0.711 & 0.000 & 0.287 & 0.002\\
1.5 & 1.0 & 225 & 400 & 1.78 & 0.758 & 0.003 & 0.212 & 0.028\\
1.5 & 1.5 & 225 & 600 & 2.67 & 0.697 & 0.051 & 0.157 & 0.095\\
\bottomrule
\end{tabular}

\vspace{0.4em}
\parbox{\linewidth}{\footnotesize $\kappa=c_{\mathrm{CM}}/c_{\mathrm{PM}}$. Columns $a=0,\dots,3$: share of decision epochs at which each action is selected (do nothing, PM, CM, PM and CM). The base case is shown in bold.}
\end{table}

\subsubsection{Degraded-capacity ratio}\label{rho_sensitiv}
\begin{figure}[htbp]
\centering
\includegraphics[width=0.75\linewidth]{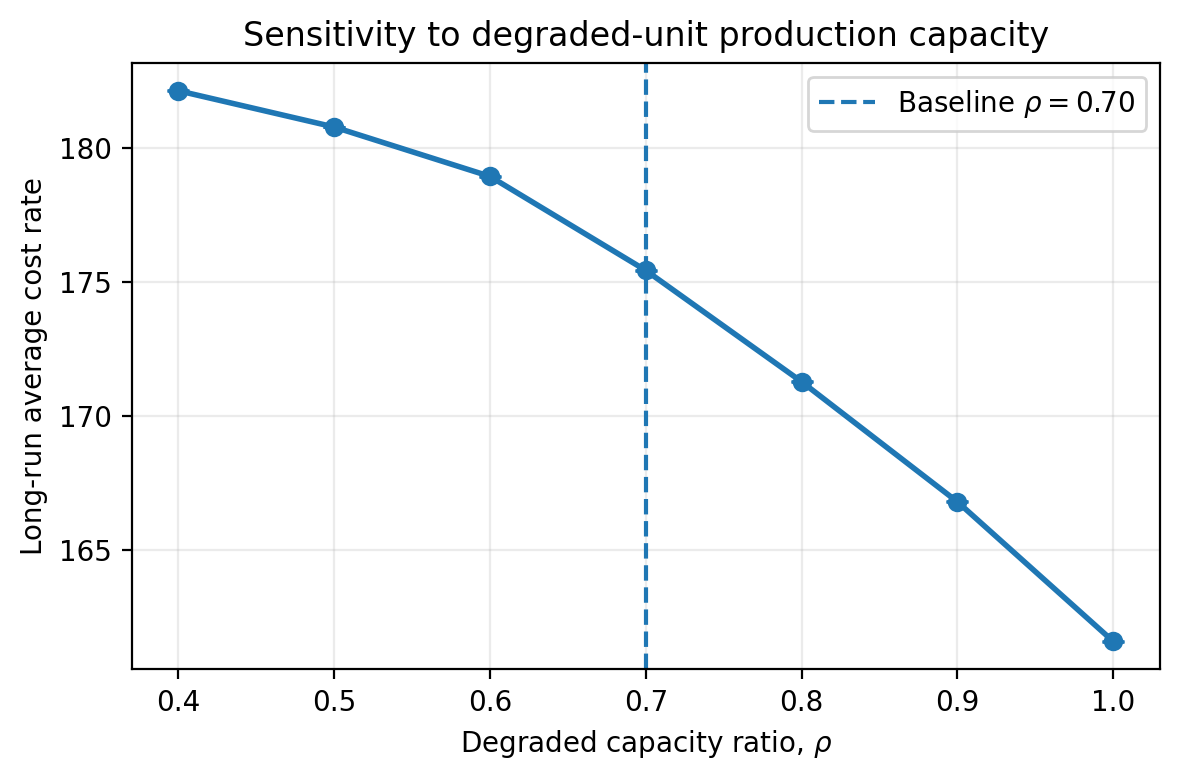}
\caption{Long-run average cost rate against the degraded-capacity ratio $\rho$. The dashed vertical line marks the base value $\rho=0.7$.}
\label{fig:rho_cost_sensitivity}
\end{figure}

The ratio $\rho$ is the fraction of nominal capacity retained by a degraded component. It enters the model through both the production capacity ($\mathrm{Cap}$) and the effective load pool ($n_{\mathrm{eff}}$), therefore a larger $\rho$ reduces shortfall costs and relieves the load on healthy components. As $\rho$ increases from 0.4 to 1.0, the long-run cost decreases monotonically from 182.1 to 161.6 (Table~\ref{tab:rho_sensitivity}). The response is nonlinear (Figure~\ref{fig:rho_cost_sensitivity}), although $\mathrm{Cap}$ is linear in $\rho$, because $\rho$ also affects the shortfall threshold, the load-sharing acceleration, and the maintenance decisions of the learned policy. As degraded components retain more capacity, preventive intervention becomes less valuable: the PM rate falls from 0.132 at $\rho=0.4$ to 0.021 at $\rho=1.0$, and renewal cycles generally lengthen. The CM rate does not decline correspondingly. More components remain degraded until they fail, so corrective maintenance partly substitutes for preventive maintenance and the CM rate varies non-monotonically.

\begin{table}[htbp]
\centering
\caption{Sensitivity to the degraded-capacity ratio $\rho$}
\label{tab:rho_sensitivity}
\small
\setlength{\tabcolsep}{3pt}
\begin{tabular}{ccccccc}
\toprule
$\rho$ & $g\pm$ SE & Mean return $\pm$ SE & PM rate & CM rate & Renewal rate & Mean cycle\\
\midrule
0.40 & $182.14\pm0.019$ & $-17{,}828.3\pm84.4$ & 0.13219 & 0.10832 & 0.06733 & 14.85\\
0.50 & $180.79\pm0.018$ & $-17{,}576.4\pm81.0$ & 0.11990 & 0.09826 & 0.06107 & 16.37\\
0.60 & $178.94\pm0.018$ & $-17{,}333.9\pm80.7$ & 0.06229 & 0.11014 & 0.03521 & 28.40\\
\textbf{0.70} & $\mathbf{175.44\pm0.011}$ & $\mathbf{-17{,}043.3\pm8.6}$ & \textbf{0.05908} & \textbf{0.10447} & \textbf{0.03340} & \textbf{29.94}\\
0.80 & $171.29\pm0.016$ & $-16{,}536.1\pm78.8$ & 0.05823 & 0.10297 & 0.03292 & 30.38\\
0.90 & $166.81\pm0.017$ & $-16{,}048.5\pm77.8$ & 0.04684 & 0.10959 & 0.04506 & 22.19\\
1.00 & $161.61\pm0.017$ & $-15{,}480.1\pm77.3$ & 0.02109 & 0.11858 & 0.02077 & 48.15\\
\bottomrule
\end{tabular}

\vspace{0.4em}
\parbox{\linewidth}{\footnotesize Metrics as in Table~\ref{tab:sensitivity_transition_rates}. The base case is shown in bold.}
\end{table}

\section{Conclusion}\label{sec8}
This paper developed a reinforcement learning framework for condition-based maintenance of load-sharing $k$-out-of-$n$ systems with three-state components. The system is modeled as a bivariate CTMC in which capacity-weighted load sharing accelerates all three transition types. The maintenance problem is formulated as an event-driven SMDP whose operating costs, including performance loss and unmet demand, accumulate over stochastic sojourn times. A tabular Double Q-learning algorithm with elapsed-time discounting $e^{-\beta\tau}$ learns the policy from simulated transitions, without knowledge of the transition rates or the holding-time distribution. The framework thus provides a tractable and flexible approach to maintenance decisions in systems where degradation, load sharing, and performance are tightly coupled, and it applies to a wide range of engineering systems with redundancy and shared load, including energy infrastructure, water utilities, and data centers.

The numerical study of a 3-out-of-6 pump station yields four main findings. First, the learned policy achieves a mean discounted return within about 1\% of the value-iteration benchmark computed on a discretized decision-time approximation, with no system failures. The two policies coincide in 20 of the 22 operational states and differ only in $(2,1)$ and $(3,1)$, where Q-learning adds PM to CM at a marginally higher maintenance cost and VI values the two actions almost equally.
Second, the learned policy has a state-dependent structure that no single scalar threshold can represent: with no failed components it waits until three components are degraded and then performs PM, whereas with two or more failed components it intervenes immediately, by CM alone or combined with PM. Third, the cost rate increases with load-sharing intensity, from 166.0 at $\eta=0$ to 183.8 at $\eta=2$, and the policy relies increasingly on CM; among the transition rates, abrupt healthy-to-failed transitions produce the largest cost increase for a given relative change. Fourth, the overall cost level is driven mainly by the absolute maintenance costs, especially the CM cost, whereas the ratio $\kappa=c_{\mathrm{CM}}/c_{\mathrm{PM}}$ shapes the action mix: below $\kappa\approx2$, PM-only interventions essentially disappear. In addition, the scaling study shows that Q-learning maintains gaps of about 1\% as the state space grows from 28 to 1{,}326 states, while its runtime grows more slowly than that of value iteration. This highlights the potential of proposed RL method as a scalable solution method for complex maintenance problems where analytical models may be intractable or partially unknown.

From a practical standpoint, substantial costs accumulate from performance loss and unmet demand before any failure occurs, hence maintenance policies based solely on failure avoidance may be suboptimal in load-sharing systems. Incorporating operational performance into the decision allows the timing and coordination of interventions to reflect these costs. The framework is intended for settings where a simulator or operational data stream is available but the degradation rates are uncertain, nonstationary, or difficult to specify analytically. The deployment process proceeds in three stages. First, the simulator is computed with component-level data, including failure rates, load-sharing exponents, and capacity ratios, estimated from maintenance records, condition-monitoring sensors, or accelerated life tests. Second, Algorithm~\ref{alg:double-smdp-ql} is run offline against the simulator to obtain the greedy policy as a lookup table mapping each state $(i,j)$ to a maintenance action. Third, the table is deployed online: whenever condition monitoring detects a component state change, the operator observes the current state, queries the table, and executes the recommended action. Decisions are therefore event-driven rather than tied to fixed inspection intervals. The table requires no computation during deployment and can be refreshed by rerunning the algorithm as new data accumulate. For the pump station it contains 22 entries, one per feasible operational state, making it directly implementable in a SCADA system or maintenance management platform. For larger systems, the deep Q-network extension discussed below provides a compact parametric policy that is equally straightforward to deploy. Several assumptions point to directions for future work. First, the perfect-maintenance assumption will be relaxed to allow imperfect repair, in which maintenance restores components to a condition better than failed but not necessarily as-good-as-new; imperfect repair could be modeled through stochastic post-action transitions or, for virtual-age formulations, an augmented state. Non-zero maintenance duration, spare-parts availability, and crew-capacity constraints could be added to represent maintenance-in-progress periods, procurement delays, and limited resources, and periodic inspection could be optimized jointly with the maintenance policy. Finally, the average-cost criterion could be optimized directly by differential Q-learning, and deep reinforcement learning could extend the approach to systems with large or continuous state spaces.

\section*{Funding}
The authors received no funding for this study.

\section*{Conflict of interest}
The authors have no relevant financial or non-financial interests to disclose.

\backmatter


\end{document}